\RequirePackage[table]{xcolor}
\documentclass[a4paper,12pt]{amsart}
\usepackage{amsfonts}
\usepackage{amsmath}
\numberwithin{equation}{section}
\usepackage{ifthen}
\usepackage{amsrefs}
\usepackage{amsthm}
\usepackage[all,cmtip]{xy}
\usepackage{amssymb}
\usepackage{hyperref}
\usepackage{xcolor}

\usepackage[utf8]{inputenc}
\usepackage{csquotes}

\usepackage{tikz}
\usetikzlibrary{shapes,backgrounds}

\usepackage{tikz-cd}

\usepackage{mathrsfs}
\usepackage{amsmath, bm}
\usepackage{tikz-cd}
\usepackage{pifont}
\usepackage{mathtools}

\usepackage{hyperref}
\usepackage{url}
\usepackage[shortlabels]{enumitem}
\usepackage[paper=a4paper,left=20mm,right=20mm,top=25mm,bottom=30mm]{geometry}
\setlist[enumerate]{topsep=0em, itemsep= -0em, parsep = 0 em, label=$(\alph*)$}
\usepackage{enumitem}

\setlist[enumerate]{itemindent=2em, listparindent=0em, leftmargin=0em}

\let\emptyset\varnothing
\nocite{*}

\newcommand{\cF}{\mathcal{F}}

\newcommand{\cT}{\mathcal{T}}

\newcommand{\cX}{\mathcal{X}}
\newcommand{\cY}{\mathcal{Y}}

\renewcommand{\mod}{\mathrm{mod}}

\DeclareMathOperator{\rad}{rad}

\DeclareMathOperator{\add}{add}

\DeclareMathOperator{\Hom}{Hom}

\DeclareMathOperator{\modd}{mod}

\DeclareMathOperator{\Ext}{Ext}

\DeclareMathOperator{\End}{End}

\DeclareMathOperator{\Modd}{Mod}
\DeclareMathOperator{\pd}{pd}
\DeclareMathOperator{\proj}{proj}
\DeclareMathOperator{\cd}{\mathcal{D}}
\DeclareMathOperator{\soc}{soc}

\newcommand{\ie}{i.e., }

\let\emptyset\varnothing

\newtheorem{TheoremS}{Theorem}[section]
\newtheorem{CorollaryS}[TheoremS]{Corollary}
\newtheorem{LemmaS}[TheoremS]{Lemma}
\newtheorem{PropositionS}[TheoremS]{Proposition}

\theoremstyle{remark}
\newtheorem{RemarkS}[TheoremS]{Remark}
\newtheorem{ExampleS}[TheoremS]{Example}
\theoremstyle{definition}
\newtheorem{DefinitionS}[TheoremS]{Definition}

\BibSpec{collection.article}{%
    +{}  {\PrintAuthors}                {author}
    +{,} { \textit}                     {title}
    +{,} { }                            {series}
    +{,} { }                            {volume}
    +{.} { }                            {part}
    +{:} { \textit}                     {subtitle}
    +{,} { \PrintContributions}         {contribution}
    +{,} { \PrintConference}            {conference}
    +{}  {\PrintBook}                   {book}
    +{,} { }                            {booktitle}
    +{,} { }                            {publisher}
    +{,} { \textit}                     {address}
    +{,} { \PrintDateB}                 {date}
    +{,} { pp.~}                        {pages}
    +{,} { }                            {status}
    +{,} { \PrintDOI}                   {doi}
    +{,} { available at \eprint}        {eprint}
    +{}  { \parenthesize}               {language}
    +{}  { \PrintTranslation}           {translation}
    +{;} { \PrintReprint}               {reprint}
    +{.} { }                            {note}
    +{.} {}                             {transition}
    +{}  {\SentenceSpace \PrintReviews} {review}
}

\begin{document}

\rmfamily


\thispagestyle{empty}

\title[On silted algebras which are tilted]{On silted algebras which are tilted} 

\date{\today}
\author{Hongwei Peng}
\author{Dong Yang}
\dedicatory{Dedicated to Steffen Koenig on the occasion of his 65th birthday}

\newcommand{\Addresses}{{
  \bigskip
  \footnotesize
  \textsc{School of mathematics, Nanjing University, 22 Hankou Road, NanJing 210093, P. R. China
}\par\nopagebreak
  \textit{E-mail address}: \texttt{hwp@nju.edu.cn}
  
  \textsc{School of mathematics, Nanjing University, 22 Hankou Road, NanJing 210093, P. R. China
}\par\nopagebreak
  \textit{E-mail address}: \texttt{yangdong@nju.edu.cn}

  }}

\maketitle

\begin{abstract}
Let $Q$ be a finite acyclic quiver and $A$ be the path algebra of $Q$. A silted algebra $B$ of type $A$ is by definition the endomorphism algebra of a $2$-term silting complex $\mathbf{P}$ over $A$. We construct from $\mathbf{P}$ two subsets $(L',R')$ of the vertex set of $Q$ and show that $B$ is a tilted algebra if and only if $L'\cap R'=\emptyset$; and when this is the case, we determine the tilting type of $B$. Our second result is to reduce the classification of silted algebras of type $A$ which are tilted to the classification of certain tilting modules over the path algebras of certain quivers obtained from $Q$.
\end{abstract} 

\section{Introduction}

Silted algebras were introduced in \cite{BZ201602} as a generalization of tilted algebras and enjoy many nice homological and representation-theoretical properties of tilted algebras. Precisely, tilted algebras are the endomorphism algebras of tilting modules over finite dimensional hereditary algebras, while silted algebras are the endomorphism algebras of $2$-term silting complexes over finite dimensional hereditary algebras. It is shown in \cite{BZ201602} that a silted algebra is either a tilted algebra or a strictly shod algebra, that is, a finite dimensional algebra of global dimension $3$ such that each indecomposable finite dimensional module is either of projective dimension $\leq 1$ or of injective dimension $\leq 1$. For a silted algebra $B$,   two necessary and sufficient conditions for $B$ being a tilted algebra is given in \cite{BZ201602}. One is homological: the global dimension of $B$ is $\leq 2$; the other one is representation-theoretical: a certain double section is a section.

The first aim of this paper is to give a combinatorial criterion to determine when a silted algebra is tilted. Let $Q$ be a finite acyclic quiver, $\mathbf{P}$ be a $2$-term silting complex over the path algebra $kQ$ of $Q$ over a field $k$, and let $B$ be the endomorphism algebra of $\mathbf{P}$. From $\mathbf{P}$ we can define a pair $(L,R)=(L(\mathbf{P}),R(\mathbf{P}))$ of subsets of the vertex set $Q_0$ of $Q$ and further construct two subsets $L'=L'(\mathbf{P})$ and $R'=R'(\mathbf{P})$ of $Q_0$ (see Sections~\ref{ss:from-P-to-LR}~and~\ref{ss:combinatorial-conditions} for the precise definitions and constructions).

\begin{TheoremS}[{Theorems~\ref{thm:combinatorial-criterion-for-B-being-tilted}~and~\ref{thm:tilting-type}}]
\label{thm:main-theorem-1-intro}
The following conditions are equivalent:
\begin{itemize}
\item[{\rm (i)}] $B$ is tilted,
\item[{\rm (ii)}] $L'\cap R'=\emptyset$.
\end{itemize}
In this case, $B$ is tilted of type $k\mu_{L'}(\delta_{L,R}(Q))$, where $\delta_{L,R}$ deletes all arrows with source in $L$ and target in $R$, and $\mu_{L'}$ reverses all arrows with target in $L'$ and with source not in $L'$.
\end{TheoremS}    

For concrete $Q$ and $\mathbf{P}$, it is easy to work out $L'$ and $R'$, so this criterion is quite practical. Using this criterion we show that if $Q$ is of type $\mathbb{A}$ or $\tilde{\mathbb{A}}$, or every vertex of $Q$ is either a source or a sink, then all silted algebras of type $kQ$ are tilted, see Corollaries~\ref{Another proof for the case A_n}, \ref{Another proof for the case affine A_n} and \ref{Easy observation}.  For $Q$ of type $\mathbb{A}$ or $\tilde{\mathbb{A}}$, this was first proved as \cite[Corollaries 1.5 and 1.6]{LZ2025}.
 
\smallskip
The second aim of this paper is to provide a classification of silted algebras which are tilted. Let $Q$ be a finite acyclic quiver. We reduce the classification of silted algebras of type $kQ$ which are tilted to the classification of certain tilting modules over $k\mu_{L'}(\delta_{L,R}(Q))$. Precisely, we show that a $2$-term tilting complex $\mathbf{P}$ over $kQ$ becomes a tilting module over $k\mu_{L'}(Q)$ under a generalized APR-tilting functor (Lemma~\ref{lem:2-term-tilting=>tilting-module}), where $L'=L'(\mathbf{P})$, and a $2$-term silting complex $\mathbf{P}$ over $kQ$ with $\End(\mathbf{P})$ being tilted becomes a $2$-term tilting complex over $k\delta_{L,R}(Q)$ under the reduction functor along the quotient map $kQ\to k\delta_{L,R}(Q)$, where $(L,R)=(L(\mathbf{P}),R(\mathbf{P}))$. This perspective helps us to give an alternative proof for the implication (ii)$\Rightarrow$(i) as well as the second statement of Theorem~\ref{thm:main-theorem-1-intro}.

\begin{TheoremS}[{Theorem~\ref{thm:classification-general-case}}]
\label{thm:main-theorem-2-intro}
The following conditions are equivalent for a finite dimensional $k$-algebra $B$:
\begin{itemize}
\item[{\rm (i)}] $B$ is a silted algebra of type $kQ$ and $B$ is tilted;
\item[{\rm (ii)}] $B$ is tilted of type $kQ$, or $B$ is isomorphic to the endomorphism algebra of a tilting module in $\mathscr{T}_{L,R}(k\mu_{L'}(\delta_{L,R}(Q)))$ for certain pairs of non-empty subsets $(L,R)$ of $Q_0$, where $\mathscr{T}_{L,R}(k\mu_{L'}(\delta_{L,R}(Q)))$ consists of certain tilting modules over $k\mu_{L'}(\delta_{L,R}(Q))$.
\end{itemize}
\end{TheoremS}

The condition for $(L,R)$ can be found in the statement of Theorem~\ref{thm:classification-general-case} and the definition of $\mathscr{T}_{L,R}(k\mu_{L'}(\delta_{L,R}(Q)))$ can be found in Section~\ref{ss:classification-tilting-case}.

\smallskip
The paper is structured as follows. In Section~\ref{s:preliminaries}, we will recall some basics on tilting modules, tilted algebras, $2$-term silting complexes and silted algebras. In Section~\ref{s:quivers}, we will recall some basics on quivers and introduce a generalized version of APR-tilting modules. In Section~\ref{s:2-term-silting-complexes-over-path-algebras}, we study some combinatorial conditions of pairs of sets of vertices of a quiver which are related to a $2$-term silting complex over the path algebra. Section~\ref{s:when-a-silted-algebra-is-tilted} is devoted to the proof of Theorem~\ref{thm:main-theorem-1-intro} and Sections~\ref{s:classification-1} and \ref{s:classification-2} are devoted to the proof of Theorem~\ref{thm:main-theorem-2-intro}.

AI is not used for any aspect of this research or the writing of this manuscript.

\medskip
\noindent{\bf Acknowledgements.} The authors thank Yu Zhou for answering their questions. The first-named author acknowledges support by the National Natural Science Foundation of China No. 12601075. The second-named author acknowledges support by National Key R\&D Program of China 2024YFA1013801.

\medskip
\noindent{\bf Notation.} Throughout let $k$ be a field. For a finite dimensional $k$-algebra $A$, by an $A$-module we mean a right $A$-module. We denote by $\Modd A$ the category of $A$-modules, by $\modd A$ the category of finite dimensional $A$-modules and by $\proj A$ the category of finitely generated projective $A$-modules. For a finite dimensional $A$-module $M$, denote by $\add(M)$ the subcategory of $\modd A$ consisting of direct summands of direct sums of finitely many copies of $M$ and by $|M|$ the number of pairwise non-isomorphic indecomposable direct summands of $M$. Denote by $\cd(\Modd A)$ the derived category of $\Modd A$, by $\cd^b(A)$ the bounded derived category of $\modd A$, and by $K^b(\proj A)$ the bounded homotopy category of $\proj A$. There are canonical embeddings $K^b(\proj A)\to \cd^b(A)\to \cd(\Modd A)$ of triangulated categories. Denote by $\tau_A$ the Auslander--Reiten translation on $\modd A$ and $\tau_{\cd^b(A)}$ the Auslander--Reiten translation on $\cd^b(A)$ (when $A$ has finite global dimension). When it causes no confusion, both will be denoted by $\tau$. Denote by $\Gamma_A$ the Auslander--Reiten quiver of $\modd A$.

\section{Preliminaries}
\label{s:preliminaries}

In this section we recall some basics on tilting modules, tilted algebras, $2$-term silting complexes and silted algebras. 

\subsection{Tilting modules and tilted algebras}
\label{ss:tilting-modules-and-tilted-algebras}
Let $A$ be a finite dimensional $k$-algebra. A finite dimensional $A$-module $M$ is called a \textbf{tilting module} provided that $\pd_AT\leq 1$, $\Ext^{1}_A(T,T)=0$ and there exists an exact sequence $0\to A\to T_1\to T_2\to 0$ with $T_1,T_2\in\text{add}(T)$. The last condition can be replaced by $|T|=|A|$.

Assume that $A$ is hereditary. A finite dimensional $k$-algebra $B$ is called a \textbf{tilted algebra of type $A$} if $B\cong\End_A(T)$ for some tilting $A$-module $T$.

The following result is a widely used characterization of tilted algebras which was proved by Liu \cite{L1993} and 
 Skowro\'{n}ski \cite{S1993} independently, but we will use the version of \cite{ASS2006}. To state the result, we introduce the notion of sections. For later use, we introduce the notion of double sections at the same time. More details can be found in \cite{RS2003} and \cite{HR1982}. 

\begin{DefinitionS}
Let $B$ be a finite dimensional $k$-algebra. Let $\mathscr{C}$ be a connected component of the Auslander--Reiten quiver $\Gamma_B$ of $B$. A connected full subquiver $\triangle$ of $\mathscr{C}$ is called a \textbf{double section} in $\mathscr{C}$ if the following conditions hold:
\begin{enumerate}
\item there are no oriented cycles in $\triangle$;
\item for each path $X_1\to X_2\to \cdots\to X_s$ in $\mathscr{C}$ with $X_1,X_s\in\triangle$ we have $X_i\in\triangle$ for $1\leq i\leq s$;
\item for each $\tau$-orbit $\mathscr{O}$ in $\mathscr{C}$ we have $1\leq |\triangle\cap\mathscr{O}|\leq 2$;
\item if $\mathscr{O}$ is a $\tau$-orbit in $\mathscr{C}$ and $|\triangle\cap \mathscr{O}|$=2, then $\triangle\cap\mathscr{O}=\{X,\tau X\}$ for some $X\in\mathscr{C}$ and there are sectional paths $I\to \cdots\to \tau X$ and $X\to \cdots\to P$, with $I$ being injective and $P$ being projective.
\end{enumerate}
$\triangle$ is said to be \textbf{faithful} if the direct sum $T_\triangle$ of its vertices is a faithful $A$-module.
$\triangle$ is called a \textbf{section}, if it satisfies conditions $(1), (2)$ and for each $\tau$-orbit $\mathscr{O}$ in $\mathscr{C}$, $|\triangle\cap\mathscr{O}|=1$.
\end{DefinitionS}

\begin{TheoremS}[{\cite[Chapter \uppercase\expandafter{\romannumeral 8}, Theorem 5.6]{ASS2006}}]
\label{Characterization of tilted algebras}

A connected finite dimensional $k$-algebra $B$ is a tilted algebra if and only if the Auslander--Reiten quiver of $B$ contains a component $\mathscr{C}$ which admits a faithful section $\triangle$ such that $\Hom_B(T_\triangle,\tau T_\triangle)=0$. Moreover, in this case, $T_\triangle$ is a tilting $B$-module with $A=\End_B(T_\triangle)$ being hereditary and $\mathscr{C}$ is the component of $B$ determined by the tilting $A$-module $D(T_\triangle)$.
\end{TheoremS}

\begin{RemarkS}
\label{rem:section=>tilted}
In Theorem~\ref{Characterization of tilted algebras} the algebra $B$ is isomorphic to $\End_A(D(T_\triangle))$ and is tilted of type $A$ and $A\cong k\triangle^{op}$.
\end{RemarkS}

\medskip
The following lemma on tilting modules over hereditary algebras will be very useful. The first two statements can be found in the proof of  \cite[Proposition 2.1]{HR1981} and the statement $(3)$ follows from the first two statements.

\begin{LemmaS}
\label{Tilting for suquivers} 

Assume that $A$ is hereditary, let $e\in A$ be an idempotent and $P_I=eA$, $A'=A/AeA$. Then we have the following:
\begin{enumerate}
\item For each tilting $A'$-module $M$ which, considered as an $A$-module, does not have non-zero injective $A$-modules as a direct summand, the $A$-module $P_I\oplus \tau^{-1}_AM$ is a tilting $A$-module.
\item For each tilting $A$-module of the form $P_I\oplus N$ with $N$ not having non-zero projective $A$-modules as a direct summand, the module $\tau_AN$ is support on $A'$ and is a tilting $A'$-module.
\item 
There exists a bijection between the set $\mathcal{T}_I^A$ and the set $\mathcal{T}_{A'}^I$, where  
$\mathcal{T}^A_I$ is the set consisting of isomorphic classes of basic tilting $A$-modules of the form $T=N\oplus P_I$ such that as an $A$-module $N$  does not have non-zero projective $A$-modules as a direct summand 
and 
$\mathcal{T}^I_{A'}$ is the set consisting of isomorphic classes of basic tilting $A'$-modules $M$ such that $M$ does not have non-zero injective $A$-modules as a direct summand.
\end{enumerate}
\end{LemmaS}

\subsection{Silting complexes and the silting theorem}
\label{ss:silting-complexes-and-silting-theorem}

Let $A$ be a finite dimensional $k$-algebra.

\begin{DefinitionS}
A complex $\mathbf{P}$ in $K^b(\proj A)$ is called a \textbf{2-term silting complex} if $P^i=0$ for $i\ne -1,0$, $\Hom_{K^b(\text{proj A})}(\mathbf{P},\mathbf{P}[1])=0$ and $K^b(\proj A)$ is the smallest triangulated subcategory which contains $\mathbf{P}$ and which is closed under direct summands. It is called a \textbf{2-term tilting complex}, if in addition $\Hom_{K^b(\proj A)}(\mathbf{P},\mathbf{P}[-1])=0$.
\end{DefinitionS}

\begin{DefinitionS}
A \textbf{torsion pair} in $\modd A$ is a pair $(\cX,\cY)$ of subcategories of $\modd A$ such that
\begin{enumerate}
\item $\Hom_A(\cX,Y)=0$ if and only if $Y\in\cY$;
\item $\Hom_A(X,\cY)=0$ if and only if $X\in\cX$.
\end{enumerate}
It is \textbf{splitting} if any indecomposable $A$-module belongs to either $\cX$ or $\cY$.
\end{DefinitionS}

It is well known that, given a torsion pair $(\cX,\cY)$ of \text{mod }A, we can construct a unique short exact sequence $0\to tM\to M\to M/tM\to 0$ for each $A$-module $M$ such that $tM\in\cX$ and $M/tM\in\cY$. 
Such a short exact sequence will be called the \textbf{canonical sequence} related to the torsion pair $(\cX,\cY)$.

\smallskip
Let $\mathbf{P}$ be a 2-term silting complex over $A$ and $B=\End_{K^b(\proj A)}(\mathbf{P})$, 
we are interested in the following four subcategories: 
\begin{align*}\cT(\mathbf{P})&=\{X\in \text{mod A}|\Hom_{\cd^b(A)}(\mathbf{P},X[1])=0\}\subseteq \modd A,\\
\cF(\mathbf{P})&=\{Y\in \text{mod A}|\Hom_{\cd^b(A)}(\mathbf{P},Y)=0\}\subseteq \modd A,\\ 
\cX(\mathbf{P})&=\Hom_{\cd^b(A)}(\mathbf{P},\cF(\mathbf{P})[1])\subseteq \modd B,\\
\cY(\mathbf{P})&=\Hom_{\cd^b(A)}(\mathbf{P},\cT(\mathbf{P}))\subseteq \modd B.
\end{align*}
Throughout this paper, we will use $F$ to denote the functor 
$\Hom_{\cd^b(A)}(\mathbf{P},-)\colon \cd^b(A)\to\modd B.$
The following conclusion states some properties  of these subcategories.

\begin{TheoremS}[{\cite[Theorem 1.1, Corollary 2.5]{BZ201601}, \cite{HKM2002}}]
\label{Silting theorem}

Let $\mathbf{P}$ be a 2-term silting complex over $A$ and $B=\End_{K^b(\proj A)}(\mathbf{P})$. Then
\begin{enumerate}
\item The pair $(\cT(\mathbf{P}),\cF(\mathbf{P}))$ is a torsion pair in $\modd A$;
\item The pair $(\cX(\mathbf{P}),\cY(\mathbf{P}))$ is a torsion pair in $\modd B$;
\item 
There are equivalences
$$F(-)\colon\cT(\mathbf{P})\to \cY(\mathbf{P})
\text{ and }
F(-[1])\colon\cF(\mathbf{P})\to \cX(\mathbf{P}).$$
\end{enumerate}
\end{TheoremS}

\subsection{Silted algebras}
\label{ss:silted-algebras}

Let $A$ be a finite dimensional hereditary $k$-algebra. A finite dimensional $k$-algebra $B$ is called a \textbf{silted algebra of type $A$} if $B\cong\End_{K^b(\proj A)}(\mathbf{P})$ for some 2-term silting complex $\mathbf{P}$ over $A$, and a \textbf{strictly shod algebra} if it has global dimension 3 and any indecomposable finite dimensional $B$-module has projective or injective dimension no greater than 1. Silted algebras enjoy many nice homological and representation-theoretical properties.

\begin{TheoremS}[{\cite[Theorem 0.2 (a)]{BZ201602}}]
\label{thm:silted-algebras-to-tilted-and-shod-algebras}
Assume that $k$ is algebraically closed. A finite dimensional $k$-algebra $B$ is a silted algebra if and only if each indecomposable algebra summand of $B$ is either a
tilted algebra or a strictly shod algebra. 
\end{TheoremS}

\begin{RemarkS}
Theorem~\ref{thm:silted-algebras-to-tilted-and-shod-algebras} was stated in \cite{BZ201602} under the assumption that $B$ is connected. But the proof there works to show this slightly more general statement. Also, the proof of the `only if' part does not use the condition that $k$ is algebraically closed, and thus for any base field $k$ the indecomposable algebra summand of a silted algebra is either a tilted algebra or a strictly shod algebra. We thank Yu Zhou for confirming this to us.
\end{RemarkS}

\medskip
Let $\mathbf{P}$ be a 2-term silting complex over $A$. Up to quasi-isomorphism we may assume that $\mathbf{P}=P_L[1]\oplus M$, where $P_L\in\proj A$ and $M$ is a tilting $A/AeA$-module, where $e\in A$ is an idempotent corresponding to $P_L$, see for example \cite[Corollary 2.6]{X2024}. We decompose further $M=N\oplus P_R$ and hence $\mathbf{P}=P_L[1]\oplus N\oplus P_R$, where $P_R\in\proj A$ and $N$ has no non-zero projective $A$-module as a direct summand. Note that since $\Hom_{K^b(\text{proj }A)}(\mathbf{P},\mathbf{P}[1])=0$, we have $\text{add}(P_R)\cap \text{add} (P_L)=0$. 
Let $\mathscr{P}$ denote a complete set of pairwise non-isomorphic indecomposable projective $A$-modules, $\mathscr{P}_L$ denote the subset of $\mathscr{P}$ consisting of indecomposable projective $A$-modules belonging to $\add(P_L)$ and $\mathscr{P}_R$ denote the subset of $\mathscr{P}$ consisting of indecomposable projective $A$-modules belonging to $\add(P_R)$. 

Next, we recall the Auslander--Reiten theory for silted algebras. For more details about Auslander--Reiten theory, the readers are referred to \cite{ARS1995} or \cite{ASS2006}.

\begin{LemmaS}[{\cite[Proposition 5.6]{BZ201601}, \cite[Lemma 3.1]{BZ201602}}] 
\label{AR theory}

Let $\mathbf{P}$ be a 2-term silting complex over $A$ and $B=\End_{K^b(\proj A)}(\mathbf{P})$. Then the following statements hold.
\begin{enumerate}
\item For any  indecomposable projective $A$-module $P$, we have $F(P[1])=0$ if and only if $P\in\mathscr{P}_R$; $F(\nu P)=0$ if and only if $P\in\mathscr{P}_L$;
\item For any indecomposable projective $A$-module $P$ which is not contained in $\mathscr{P}_R\cup\mathscr{P}_L$, we have that both of $F(\nu P)$ and $F(P[1])$ are indecomposable and there is an almost split sequence $$\xymatrix@1{0\ar[r]&F(\nu P)\ar[r]&F(\nu P/\soc(\nu P))\oplus F((\rad P)[1])\ar[r]&F(P[1])\ar[r]&0;}$$
\item For each $P\in\mathscr{P}_{L}$, $F(P[1])$ is indecomposable projective and in this case,  there is a right minimal almost split morphism in mod $B$
$$F(\nu P/\soc(\nu P))\oplus F((\rad P)[1])\to F(P[1]);$$
\item 
For each $P\in\mathscr{P}_{R}$, $F(\nu P)$ is indecomposable injective and in this case,  there is a right minimal almost split morphism in mod $B$ 
$$F(\nu P)\to F(\nu P/\soc(\nu P))\oplus F((\rad P)[1]);$$
\item Any almost split sequence in \text{mod }B lies entirely in either $\cX(\mathbf{P})$ or $\cY(\mathbf{P})$, or else it is of the form in the second statement. 
\end{enumerate}
\end{LemmaS}

For a given 2-term silting complex $\mathbf{P}$, start with the sets $\mathscr{P}_L$ and $\mathscr{P}_{R}$, we can construct two more subsets $\mathscr{P}_{L'}$ and $\mathscr{P}_{R'}$ of $\mathscr{P}$. 
More precisely, a non-zero indecomposable projective $A$-module $P_i$ is contained in $\mathscr{P}_{L'}$ if and only if there exists in the Auslander--Reiten quiver $\Gamma_B$ of $\mod B$ a path  $F(P_i[1])\to \cdots\to F(P_l[1])$ for some $P_l\in\mathscr{P}_L$; 
and a non-zero indecomposable projective $A$-module $P_j$ is contained in $\mathscr{P}_{R'}$ if and only if there exists in $\Gamma_B$ a path $F(\nu P_r)\to \cdots\to F(\nu P_j)$ for some $P_r\in\mathscr{P}_R$.

We end this section with a conclusion which provides a concrete construction of a double section for a silted algebra.

\begin{TheoremS}[{\cite[Theorem 3.2]{BZ201602}}]
\label{Double sections of silted algebras}

Let $\mathbf{P}$ be a 2-term silting complex over $A$, $B=\End_{K^b(\proj A)}(\mathbf{P})$, and $\triangle=\triangle_{\mathbf{P}}$ be the subquiver  of $\Gamma_B$ formed by $F(P[1])$ with $P\in\mathscr{P}_{L'}$ and $F(\nu P)$ with $P\in \mathscr{P}_{R'}\cup(\mathscr{P}/\mathscr{P}_{L'}))$. Write $B=B_1\times\cdots\times B_r$, where $B_1,\cdots,B_r$ are indecomposable algebra summands of $B$. For $1\leq i\leq r$, let $\triangle_i$ be the part of $\triangle$ in $\Gamma_{B_i}$. Then $\triangle_i$ is a faithful double section in some component of $\Gamma_{B_i}$. Moreover, $\triangle_i$ is a section if and only if $B_i$ is tilted. 
\end{TheoremS}

\begin{RemarkS}
Theorem~\ref{Double sections of silted algebras} was stated in \cite{BZ201602} under the assumption that $B$ is connected. But this more general statement is also true. We thank Yu Zhou for confirming this to us (see \cite[Remark 3.4]{BZ201602} for the first statement).
\end{RemarkS}

\section{Quivers}
\label{s:quivers}

In this section, we recall some basics on quivers, introduce a generalized version of APR-tilting modules and establish a result on the reduction functor along a certain quotient of the path algebra of a quiver.

\subsection{Quivers}

Let $Q$ be a finite quiver. We denote by $Q_0$ and $Q_1$ the set of vertices and the set of arrows of $Q$, respectively. For an arrow $\alpha$, we denote by $s(\alpha)$ and $t(\alpha)$ the source and the target of $\alpha$, respectively. For two arrows $\alpha$ and $\beta$ with $t(\alpha)=s(\beta)$, denote by $\alpha\beta$ the concatenation. The path algebra $kQ$ of $Q$ is a finite dimensional $k$-algebra if and only if $Q$ is acyclic, that is,  $Q$ has no oriented cycles. For $i\in Q_0$, let $P_i$ and $I_i$ be the indecomposable projective and injective $kQ$-module associated with $i$, respectively. For a subset $V$ of $Q_0$, let $P_V=\bigoplus_{i\in V}P_i$ and $I_V=\bigoplus_{i\in V}I_i$. Later when we encounter modules over path algebras of different quivers with the same vertex set, we will use $P_V^{kQ}$ and $I_V^{kQ}$ to avoid confusion.

We say that a subset $V$ of $Q_0$ is \textbf{successor-closed} if it is closed under successors and \textbf{predecessor-closed} if it is closed under predecessors.

\subsection{The quiver of type ${\mathbb{A}}$ with linear orientation}
For an integer $n\geq 1$, let $\overrightarrow{\mathbb{A}}_n$ denote the following quiver of type $\mathbb{A}_n$ with linear orientation:
\[
n\to n-1\to \cdots\to 2\to 1.
\]

The following lemma is well-known.
\begin{LemmaS}
\label{lem:projective-injective-for-quivers}
Let $Q$ be a connected finite acyclic quiver and $i\in Q_0$. Then $P_i$ is an injective $kQ$-module if and only if $Q\cong \overrightarrow{\mathbb{A}}_n$ and $i$ is the unique source of $Q$.
\end{LemmaS}

\subsection{Generalized APR tilting modules}
\label{ss:the-generalized-APR-tilting-module}

Let $Q$ be a finite acyclic quiver and let $V\subset Q_0$ be a subset. Put $T_V=\tau_{kQ}^{-1}P_V\oplus \bigoplus_{j\notin V} P_j\in\modd kQ$. 

\begin{PropositionS}
\label{The generalized APR tilting complex}
\label{prop:generalized-APR}

The module $T_V$ is a tilting $kQ$-module if and only if $V$ is successor-closed and each connected component $C$ of $Q$ satisfies one of the following two conditions:
\begin{itemize}
\item[{\rm (1)}] $C$ is not isomorphic to  $\overrightarrow{\mathbb{A}}_n$ for any $n$;
\item[{\rm (2)}] $C$ is isomorphic to  $\overrightarrow{\mathbb{A}}_n$ for some $n$ and $V\cap C_0\neq C_0$.
\end{itemize}
\end{PropositionS}
\begin{proof} 
We may assume that $Q$ is connected. 
By abuse of notation, let $V$ denote the full subquiver of $Q$ with vertex set $V$. If $V$ is successor-closed, then $P_V$ is supported on $V$. If the condition (1) or (2) is satisfied, then $P_V$ has no non-zero direct summands which is injective over $kQ$. Therefore the `if' part follows by Lemma~\ref{Tilting for suquivers} (1). For the `only if' part, notice that if $V$ is not successor-closed, then $P_V$ is not supported on $V$, and hence by Lemma~\ref{Tilting for suquivers} (2), $T_V$ is not a tilting $kQ$-module; if $Q$ is isomorphic to  $\overrightarrow{\mathbb{A}}_n$ and $V=Q_0$, then $P_V=kQ$ contains a non-zero injective direct summand and hence $T_V$ is not a tilting $kQ$-module.
\end{proof}

\begin{RemarkS}
If $Q$ is isomorphic to $\overrightarrow{\mathbb{A}}_n$ and $V=Q_0$, then we may redefine $T_V$ as $\tau_{\cd^b(kQ)}^{-1}(kQ)$, which is not a tilting module but a 2-term tilting complex over $kQ$.
\end{RemarkS}

For a subset $V$ of $Q_0$ satisfying the condition in Proposition~\ref{prop:generalized-APR}, the tilting module $T_V$ defined above will be called a \textbf{generalized APR-tilting module}. When $V$ consists of exactly one vertex $i$ which is a sink of $Q$ (that is, there are no arrows with source $i$), it is the APR-tilting module introduced in \cite{APR1979}, which yields the Bernstein--Gelfand--Ponomarev reflection functors. In this case, $\End_{kQ}(T_V)$ is isomorphic to the path algebra of the quiver obtained from $Q$ by reversing all arrows with target $i$. This is also true for generalized APR-tilting modules. 

Let $V$ be a subset of $Q_0$ satisfying the condition in Proposition~\ref{prop:generalized-APR}. Let $\mu_V(Q)$ be the quiver obtained from $Q$ by reversing all arrows with target in $V$ and with source not in $V$.

\begin{PropositionS}
\label{The generalized APR tilted cases}
\label{prop:APR-vs-mutation}

$\End_{kQ}(T_V)\cong k\mu_{V}(Q)$. 
\end{PropositionS}
\begin{proof}
We may assume that $Q$ is connected. First, since $V$ is successor-closed, it follows that the full subquiver of $\Gamma_{kQ}$ with vertices $P_j$ ($j\notin V$) is isomorphic to the full subquiver of $Q$ with vertices $j\notin V$, and that the full subquiver of $\Gamma_{kQ}$ with vertices $\tau^{-1}P_i$ ($i\in V$) is isomorphic to the full subquiver of $Q$ with vertices $i\in V$. Secondly, $\Hom_{kQ}(\tau^{-1}P_V,\bigoplus_{j\notin V}P_j)=0$, which implies that there are no arrows from $\tau^{-1}P_i$ ($i\in V$) to $P_j$ ($j\notin V$) in $\Gamma_{kQ}$. Thirdly, the number of arrows from $P_j$ ($j\notin V$) to $\tau^{-1}P_i$ ($i\in V$) in $\Gamma_{kQ}$ equals the number of arrows from $P_i$ to $P_j$ in $\Gamma_{kQ}$, which equals the number of arrows from $j$ to $i$ in $Q$. Summing these up, we see that the full subquiver of $\Gamma_{kQ}$ with vertices $\tau^{-1}P_i$ ($i\in V$) and $P_j$ ($j\notin V$) is isomorphic to $\mu_V(Q)$, which is connected. Moreover, these indecomposable direct summands of $T_V$ are in different $\tau$-orbits. This means that they form a section in the Auslander--Reiten quiver of $kQ$. It follows that $\End_{kQ}(T_V)\cong k\mu_{V}(Q)$. 
\end{proof}

Consider the torsion pairs $(\cT(T_V),\cF(T_V))$ in $\modd kQ$ and $(\cX(T_V),\cY(T_V))$ in $\modd k\mu_V(Q)$ induced by the tilting module $T_L$. There is a triangle equivalence
\[
\tilde{F}_V=\mathbb{R}\Hom_{kQ}(T_V,-)\colon \cd^b(kQ)\to \cd^b(k\mu_V(Q))
\]
which induces $k$-linear equivalences
\begin{align*}
F_V=\Hom_{\cd^b(kQ)}(T_V,-)|_{\cT(T_V)}&\colon \cT(T_V)\longrightarrow \cY(T_V),\\
F'_V=\Hom_{\cd^b(kQ)}(T_V,-[1])|_{\cF(T_V)}&\colon \cF(T_V)\longrightarrow \cX(T_V).
\end{align*}
For an indecomposable $kQ$-module $M$, we have
\begin{align*}
\Hom_{\cd^b(kQ)}(T_V,M[m])&=\Hom_{\cd^b(kQ)}(\tau^{-1}P_V\oplus\bigoplus_{j\notin V}P_j,M[m])\\
&\cong\Hom_{\cd^b(kQ)}(\bigoplus_{j\notin V}P_j,M[m])\oplus D\Hom_{\cd^b(kQ)}(M[m],\nu\tau^{-1}P_V)\\
&=\Hom_{\cd^b(kQ)}(\bigoplus_{j\notin V}P_j,M[m])\oplus D\Hom_{\cd^b(kQ)}(M,P_V[1-m]).
\end{align*}
It is clear that $\Hom_{\cd^b(kQ)}(\bigoplus_{j\notin V}P_j,M[m])=0$ unless $m=0$, and $\Hom_{\cd^b(kQ)}(\bigoplus_{j\notin V}P_j,P_i)=0$ for $i\in V$ since $V$ is successor-closed. Moreover, $\Hom_{\cd^b(kQ)}(M,P_V[1-m])=0$ unless $m=0,1$, and $\Hom_{\cd^b(kQ)}(M,P_V)=0$ if $M\not\cong P_i$ for any $i\in V$, $\Hom_{\cd^b(kQ)}(P_i,P_V[1])=0$ for $i\in V$. It follows that there is an isomorphism in $\cd^b(k\mu_V(Q))$
\begin{align}
\label{eq:tilting-functor}
\tilde{F}_V(M)\cong\begin{cases} F'_V(M)[-1] & \text{if }M\cong P_i\text{ for }i\in V,\\
F_V(M)& \text{otherwise}.
\end{cases}
\end{align}
Moreover,
\begin{align*}
F_V(\tau^{-1}P^{kQ}_i)&=\tilde{F}_V(\tau^{-1}P^{kQ}_i)=P^{k\mu_V(Q)}_i~~(i\in V),\\
F_V(P^{kQ}_j)&=\tilde{F}_V(P^{kQ}_j)=P^{k\mu_V(Q)}_j~~(j\notin V);\\
F_V(I^{kQ}_j)&=\tilde{F}_V(I^{kQ}_j)=\tilde{F}_V(\nu P^{kQ}_j)=\nu\tilde{F}_V(P^{kQ}_j)=I^{k\mu_L(Q)}_j~~(j\notin V),\\
F'_V(P^{kQ}_i)&=\tilde{F}_V(P^{kQ}_i)[1]=\tilde{F}_V(\nu(\tau^{-1}P^{kQ}_i)[-1])[1]= \nu\tilde{F}_V((\tau^{-1}P^{kQ}_i))=I^{k\mu_V(Q)}_i~~(i\in V).
\end{align*} 

To summarize, we have
\begin{LemmaS}
\label{lem:torsion-pair-induced-by-APR-tilting}
Both $(\cT(T_V),\cF(T_V))$ and $(\cX(T_V),\cY(T_V))$ are splitting torsion pairs with
\begin{align*}
\cF(T_V)=\add(P^{kQ}_i\mid i\in V),~~\text{and}~~
\cX(T_V)&=\add(I^{k\mu_I(Q)}_i\mid i\in V).
\end{align*}
Moreover, 
\begin{align*}
F'_V(P^{kQ}_i)&=I^{k\mu_V(Q)}_i ,~~F_V(\tau^{-1}P^{kQ}_i)=P^{k\mu_V(Q)}_i ~~(i\in V),\\
F_V(I^{kQ}_j)&=I^{k\mu_V(Q)}_j,~~F_V(P^{kQ}_j)=P^{k\mu_V(Q)}_j~~(j\notin V).
\end{align*}
\end{LemmaS}

\subsection{Reduction}
\label{ss:reduction}

Let $Q$ be a finite acyclic quiver, $V$ be a subset of $Q_0$ and $R$ be a set of paths $p$ with source in $V$ such that they do not contain one another as subpath. Let $\bar{A}$ be the quotient of $A=kQ$ by the ideal generated by $R$. Denote by $\pi$ the quotient map $A\to\bar{A}$, and let $\pi_*\colon\cd^b(A)\to\cd^b(\bar{A})$ be the derived reduction functor and $\pi^*\colon\cd^b(\bar{A})\to\cd^b(A)$ the derived induction functor. $(\pi_*,\pi^*)$ is an adjoint pair of triangle functors.

Let $\mod_{V^c}A$ denote the subcategory of $\mod A$ consisting of the $A$-modules $M$ which are supported on the complement of $V$ in $Q_0$, \ie $Me_{i}=0$ for any $i\in V$. $\pi^*$ identifies $\mod\bar{A}$ with the full subcategory of $\mod A$ which consists of $A$-modules $M$ such that $Mp=0$ for any $p\in R$, and therefore restricts to an equivalence $\pi^*|_{\mod_{V^c}\bar{A}}\colon\mod_{V^c}\bar{A}\to \mod_{V^c}A$. Next we show that $\pi_*$ restricts to a functor $\pi_*|_{\mod_{V^c}A}\colon \mod_{V^c}A\to \mod_{V^c}\bar{A}$, which is a quasi-inverse of $\pi^*|_{\mod_{V^c}\bar{A}}\colon\mod_{V^c}\bar{A}\to \mod_{V^c}A$. Due to the adjunction, it suffices to show the first statement.

Let $M\in\mod_{V^c}A$. Consider the short exact sequence
\[
\xymatrix{0\ar[r] & \mathrm{ker}(\pi)\ar[r] & A\ar[r]^\pi & \bar{A}\ar[r] & 0}
\]
of $A$-bimodules. Applying $M\otimes_A^{\mathbb{L}}-$ to it, we obtain a triangle in $\cd^b(A)$
\[
\xymatrix@R=0.5pc{M\otimes_A^{\mathbb{L}}\mathrm{ker}(\pi)\ar[r] & M\otimes_A^{\mathbb{L}}A\ar[r]^\pi \ar@{=}[d] & M\otimes_A^{\mathbb{L}}\bar{A}\ar[r] \ar@{=}[d] & M\otimes_A^{\mathbb{L}}\mathrm{ker}(\pi)[1]\\
& M & \pi^*\pi_*(M) &}.
\]
Because $\mathrm{ker}(\pi)$ is projective as a left $A$-module, we have 
\[
M\otimes_A^{\mathbb{L}}\mathrm{ker}(\pi)=M\otimes_A \mathrm{ker}(\pi),
\]
which vanishes because $M\otimes p=Me_{s(p)}\otimes p=0$ for $p\in R$. It follows that $\pi^*\pi_*(M)\cong M$ and $\pi_*(M)$ has cohomology concentrated in degree $0$ and $H^0(\pi_*(M))\in\mod_{V^c}\bar{A}$. By abuse of notation, we will write $\pi_*(M)=M$, since they correspond to the same representation over $Q'$. To summarize, we have

\begin{LemmaS}
\label{lem:reduction-by-deleting-paths}
$\pi_*$ restricts to an equivalence $\pi_*|_{\mod_{V^c}A}\colon\mod_{V^c}A\to\mod_{V^c}\bar{A}$ with quasi-inverse $\pi^*|_{\mod_{V^c}\bar{A}}\colon \mod_{V^c}\bar{A}\to\mod_{V^c}A$.
\end{LemmaS}

\section{2-term silting complexes over path algebras}
\label{s:2-term-silting-complexes-over-path-algebras}

In this section, we study some combinatorial conditions on pairs of subsets of the vertex set of a quiver and study the relation between such pairs and $2$-term silting complexes over the path algebra.

\subsection{Some combinatorial conditions}
\label{ss:combinatorial-conditions}
Let $Q$ be a finite acyclic quiver. 
Let $L$ and $R$ be two subsets of $Q_0$ with $L\cap R=\emptyset$. By an arrow (respectively, a path) from $R$ to $L$ we mean an arrow (respectively, a path) from a vertex in $R$ to a vertex in $L$.
Define two new subsets $L'$ and $R'$ of $Q_0$: $L'$ consists of vertices $l'$ such that there exists a path (including trivial paths) $l\to\cdots\to l'$ with $l\in L$ and no vertices along such a path is contained in $R$, and $R'$ consists of verteices $r'$ such that  there exists a path (including trivial paths) $r'\to\cdots\to r$ with $r\in R$ and no vertices along such a path is contained in $L$. We call $L'$ the \textbf{successor-closure} of $L$ against $R$ and $R'$ the \textbf{predecessor-closure} of $R$ against $L$.  Consider the conditions:
\begin{itemize}
\item[(S1)]  There are no paths from $R$ to $L$.
\item[(S2)] $L'\cap R'=\emptyset$.
\item[(S3)] There are no paths from $L$ to $R$.
\item[(S4)] There are no arrows from $L$ to $R$.
\end{itemize}
Note that (S1)+(S3) implies (S2), and if $L$ or $R$ is empty, then all the four conditions are satisfied.

\begin{LemmaS}
\label{lem:equivalent-conditions-for-(S2)}
\label{General conditions for being tilted} 

We have $L\cap R'=R\cap L'=\emptyset$.
Moreover, the following conditions are equivalent:
\begin{itemize}
\item[{\rm (i)}] the condition (S2) is satisfied, \ie $L'\cap R'=\emptyset$;
\item[{\rm (ii)}] each path from $L$ to $R$ of length at least $2$ contains an arrow from $L$ to $R$.
\end{itemize}
Consequently, if (S2) is satisfied, then (S3) and (S4) are equivalent.
\end{LemmaS}
\begin{proof}
For the first statement, 
suppose that $R\cap L'\neq \emptyset$ and $m\in R\cap L'$. Then there exists a path $l\to \cdots\to m$ in $Q$ with $l\in L$ and none of the vertices in this path belongs to $R$. But $m\in R$,  a contradiction.  Similarly, we can show $L\cap R'=\emptyset$.

Next, we prove the second statement.

[(i)$\Rightarrow$(ii)] Assume $L'\cap R'=\emptyset$. 
Suppose that there is a path $p$ from $L$ to $R$ of length at least $2$ which does not contain an arrow from $L$ to $R$. Then it must contain a subpath from $L$ to $R$ of length at least $2$ whose vertices, except the source and the target, belong to neither $L$ nor $R$. This means that all these vertices belong to $L'\cap R'$, a contradiction.

[(ii)$\Rightarrow$(i)] Assume $L'\cap R'\ne \emptyset$ and $m\in L'\cap R'$. 
Then there is a path $l\to \cdots \to m$ with $l\in L$ such that no vertices in this path belong to $R$ and a path $m\to \cdots\to r$ with $r\in R$ such that no vertices in this path belong to $L$. The concantenation $l\to \cdots \to m\to \cdots\to r$ is then a path from $L$ to $R$ of length at least $2$ which does not contain an arrow from $L$ to $R$.

Finally, the last statement follows from the second statement.
\end{proof}

\begin{LemmaS}
\label{lem:arrows-from-L'}
Assume that the condition (S2) is satisfied. Let $i\in L'$ and $j\notin L'$. If there is an arrow $i\to j$, then $i\in L$ and $j\in R$.
\end{LemmaS}
\begin{proof}
Let $\alpha\colon i\to j$ be an arrow. Then there exists a path $l\to \cdots\to i\to j$ with $l\in L$. Therefore $j$ has to be in $R$, otherwise $j\in L'$, and hence $i\in L$, otherwise $i\in L'\cap R'$, a contradiction.
\end{proof}

\begin{LemmaS}
\label{lem:equivalent-conditions-for-(S3)}
The following conditions are equivalent:
\begin{itemize}
\item[{\rm (i)}] the condition (S3) is satisfied, \ie there are no paths from $L$ to $R$; 
\item[{\rm (ii)}] $L'$ is successor-closed in $Q$;
\item[{\rm (iii)}]  $R'$ is predecessor-closed in $Q$.
\end{itemize}
\end{LemmaS}
\begin{proof}
We prove (i)$\Leftrightarrow$(ii) only. The proof for (i)$\Leftrightarrow$(iii) is similar.
Assume there are no paths from $L$ to $R$. Then every successor of vertices in $L$ belongs to $L'$, and hence $L'$ is successor-closed. Conversely, assume that there is a path from $l\in L$ to $r\in R$. Then $r$ is a successor of $l$ but it does not belong to $L'$, and hence $L'$ is not successor-closed.
\end{proof}

\subsection{From 2-term silting complexes to subsets of vertices}
\label{ss:from-P-to-LR}

Let $Q$ be a finite acyclic quiver and $\mathbf{P}$ be a 2-term silting complex over $A=kQ$. Assume that $\mathbf{P}$ is basic.

Recall that we can write $\mathbf{P}=P_L[1]\oplus N\oplus P_R$ where $P_L,P_R\in\proj A$ and $N$ has no non-trivial direct summands in $\proj A$ or $(\proj A)[1]$. We have introduced in Section~\ref{ss:silted-algebras} subsets $\mathscr{P}_{L}$, $\mathscr{P}_{R}$, $\mathscr{P}_{L'}$ and $\mathscr{P}_{R'}$ of $\mathscr{P}=\{P_i\mid i\in Q_0\}$. Put
\begin{align*}
L=L(\mathbf{P})=\{i\in Q_0\mid P_i\in\mathscr{P}_L\}\hspace{5pt} \text{and}\hspace{5pt} R=R(\mathbf{P})=\{i\in Q_0\mid P_i\in\mathscr{P}_R\}.
\end{align*}
Let $L'$ be the successor closure of $L$ against $R$ and $R'$ be the predecessor closure of $R$ against $L$. Then $\mathscr{P}_{L'}=\{P_i\mid i\in L'\}$ and $\mathscr{P}_{R'}=\{P_i\mid i\in R'\}$, according to the proof of \cite[Theorem 3.2]{BZ201602}.
 The relationship of these sets can be seen in the following picture:
$$\begin{tikzpicture}
   \draw[rounded corners=5pt] (0,0) rectangle (6.5,3) node at (0.25,0.25) {$Q_0$};
   
    \draw[rounded corners=5pt] (1,1) rectangle (2,2) node at (1.4,1.25) {$R$}; 
    
    \draw[rounded corners=5pt] (0.5,0.4) rectangle (3.4,2.4) node at(0.90,0.65) {$R'$};
    
    \draw[rounded corners=5pt] (3,0.5) rectangle (6,2.5) node at(5.6,0.75){$L'$};
    
     \draw[rounded corners=5pt] (4.5,1) rectangle (5.5,2) node at(5.1,1.25)  {$L$};
\end{tikzpicture}
$$
\noindent It follows from the condition $\Hom_{K^b(\proj A)}(\mathbf{P},\mathbf{P}[1])=0$ that $\Hom_A(P_L,P_R)=0$, so the condition (S1) in Section~\ref{ss:combinatorial-conditions} is satisfied. But (S2), (S3) and (S4) may fail in general. Later we will show that $\End_{K^b(\proj A)}(\mathbf{P})$ is tilted if and only if (S2) is satisfied (Theorem~\ref{thm:combinatorial-criterion-for-B-being-tilted}), and $\mathbf{P}$ is tilting if and only if (S3) is satisfied (Lemma~\ref{lem:condition-for-tilting}).

Now we remove the constraint that $\mathbf{P}$ is basic. Then there exists a basic $2$-term silting complex $\mathbf{P}'$ such that $\add(\mathbf{P})=\add(\mathbf{P}')$. We define $(L(\mathbf{P}),R(\mathbf{P}))=(L(\mathbf{P}'),R(\mathbf{P}'))$.

\subsection{From subsets of vertices to 2-term silting complexes}
\label{ss:existence-of-2-term-silting}
Let $Q$ be a finite acyclic quiver and $A=kQ$.
Let $L$ and $R$ be two disjoint subsets of $Q_0$. Let $Q'$ be the quiver obtained from $Q$ by deleting the vertices in $L$ and $Q''$ be the quiver obtained from $Q'$ by further deleting the vertices in $R$. Put $A':=kQ'$ and $A'':=kQ''$. We remark that a finite dimensional $A''$-module is injective when considered as an $A'$-module only if it is injective over $A''$. A connected component $C$ of $Q''$ is said to be \textbf{silting-resisting} if it is isomorphic to $\overrightarrow{\mathbb{A}}_m$ for some $m\geq 1$, it is predecessor-closed in $Q'$ and there are no paths in $Q$ from the unique source of $C$ to $L$. Note that when $L=\emptyset$, the third condition here is automatically satisfied.

\begin{PropositionS}\label{Main theorem 2}
\label{prop:existence-of-2-term-silting}

The following conditions are equivalent:
\begin{itemize} 
\item[{\rm (i)}] there exists a basic 2-term silting complex $\mathbf{P}$ over $A$ with $(L(\mathbf{P}),R(\mathbf{P}))=(L,R)$;
\item[{\rm (ii)}] the condition (S1) is satisfied, and $Q''$ does not have silting-resisting connected components.  
\end{itemize}
\end{PropositionS}

\begin{proof} 

[(i)$\Rightarrow$(ii)] Assume that $\mathbf{P}$ is a basic 2-term silting complex over $A$ such that $(L(\mathbf{P}),R(\mathbf{P}))=(L,R)$. Then $(L,R)$ satisfies (S1). We suppose that $Q''$ has a silting-resisting component $C$, and let $c$ be the unique source of $C$. Write $\mathbf{P}=P_L[1]\oplus N\oplus P_R$ with $N$ as an $A$-module having no non-zero projective direct summands. Note that $N$ as an $A'$-module may have projective direct summands. Let $R'=\{j\in Q'_0\mid P^{A'}_j \in \add(N)\}$ and write $N=N'\oplus P^{A'}_{R'}$. Let $Q'''$ be the quiver obtained from $Q''$ by deleting the vertices in $R'$ and put $A'''=kQ'''$. By Lemma~\ref{Tilting for suquivers}, there exists a tilting $A'''$-module $M$ which, as an $A'$-module, has no non-zero injective direct summands, such that $N'=\tau_{A'}^{-1}M$. Since there are no paths in $Q$ from $c$ to $L$, it follows that $P^{A'}_j$ is projective as an $A$-module for all $j\in C_0$. Therefore all vertices of $C$ are not in $R'$, and $C$ is a connected component of $Q'''$. Now the restriction of $M$ to $kC$ is a tilting $kC$-module which, as an $A'$-module, has no non-zero injective direct summands. But $P^{kC}_c$ has to be a direct summand of $M$, because $C$ is isomorphic to some $\overrightarrow{\mathbb{A}}_m$, and $P^{kC}_c$ is injective as an $A'$-module, because $C$ is predecessor-closed in $Q'$, a contradition.

[(ii)$\Rightarrow$(i)] Assume (ii). We need to find an $A'$-module $N$ which, as an $A$-module, has no non-zero projective direct summands, such that $N\oplus P_R$ is a tilting $A'$-module. There are three cases according to the connected components of $Q''$.

Case 1: $Q''$ does not have connected components which are isomorphic to $\overrightarrow{\mathbb{A}}_m$ for any positive integer $m$. 
In this case, the regular $A''$-module $A''$ is a tilting $A''$-module and does not have non-zero injective $A''$-module as a summand, which implies that $A''$ considered as an $A'$-module does not have non-zero injective $A'$-module as a summand. 
Obviously, $A''$ is a tilting $A''$-module. 
Then according to Lemma \ref{Tilting for suquivers} (1), $\tau^{-1}_{A'}A''\oplus P_R$ is a tilting $A'$-module. 
Obviously, considered as an $A'$-module $N=\tau^{-1}_{A'}A''$ does not have non-zero projective $A'$-modules as a summand. Hence considered as an $A$-module, $N$ does not have non-zero projective $A$-modules as a summand, as desired.

Case 2: $Q''$ has connected components which are isomorphic to $\overrightarrow{\mathbb{A}}_m$ for some positive integer $m$, but each such component is not predecessor-closed in $Q'$.  
In this case $N=\tau^{-1}_{A'}A''$ still works as in Case 1. The regular $A''$-module does have non-zero injective direct summands as $A''$-module, but these direct summands are not injective over $A'$, since the connected components of $Q''$ which are isomorphic to some $\overrightarrow{\mathbb{A}}_m$ are not predecessor-closed in $Q'$.

Case 3: $Q''$ admits connected components which are isomorphic to $\overrightarrow{\mathbb{A}}_m$ for some positive $m$ and which are predecessor-closed in $Q'$ such that there exist paths from the source of each such component to L. Let $C_1,\ldots,C_r$ be these connected components and $c_1,\ldots,c_r$ be their sources. Let $Q'''$ be the quiver obtained from $Q''$ by deleting $c_1,\ldots,c_r$ and put $A'''=kQ'''$. Now all connected components of $Q'''$ which are isomorphic to $\overrightarrow{\mathbb{A}}_m$ for some $m$ are not predecessor-closed in $Q'$. Applying Case 2 with $Q''$ replaced by $Q'''$, we obtain an $A'$-module $N'$ which does not have a projective $A'$-module as a direct summand such that $N'\oplus \bigoplus_{a=1}^r P^{A'}_{c_a}\oplus P_R$ is a tilting $A'$-module. Since there exist paths from $c_a$ ($1\leq a\leq r$) to $L$, it follows that $P^{A'}_{c_a}$ is not projective over $A$. Therefore $N=N'\oplus \bigoplus_{a=1}^r P^{A'}_{c_a}$ is as desired.
\end{proof}

We illustrate Proposition~\ref{prop:existence-of-2-term-silting} with two examples.

\begin{ExampleS}

Let $Q$ be the quiver
\begin{center}
\begin{tikzpicture}
\node (00) at (0,0) {$2$};
\node (51) at (0.5,1) {$3$};
\node (10) at (1,0) {$1$};
\node (20) at (2,0) {$5$};
\node (151) at (1.5,1) {$4$};
\path [->] (00) edge (51) edge (10);
\path [->] (51) edge (10);
\path [->] (10) edge (20) edge (151);
\end{tikzpicture}
\end{center}
and take $L=\{3\}$, $R=\{1\}$. 
Then $Q'$ and $Q''$ are

\begin{center}
\begin{tikzpicture}
\node at (-1,0) {$Q'=$};
\node (00) at (0,0) {$2$};
\node (10) at (1,0) {$1$};
\node (20) at (2,0) {$5,$};
\node (151) at (1.5,1) {$4$};
\path [->] (00)  edge (10);
\path [->] (10) edge (20) edge (151);
\end{tikzpicture}\hspace{10pt}
\begin{tikzpicture}
\node at (-1,0) {$Q''=$};
\node (00) at (0,0) {$2$};
\node (151) at (1.5,1) {$4$};
\node (20) at (2,0) {$5$};
\end{tikzpicture}
\end{center}
\noindent
Obviously, $Q''$ has three connected components which are all of type $\overrightarrow{\mathbb{A}}_1$.  The components $4$ and $5$ are not predecessor-closed in $Q'$, and the component $2$ is predecessor-closed in $Q'$ but there exists a path from $2$ to $3\in L$. Then according to Proposition~\ref{prop:existence-of-2-term-silting}, there exists some $A$-module $N$ which does not have non-zero projective $A$-module as a summand such that $P_3[1]\oplus N\oplus P_1$ is a 2-term silting complex. 
The proof of Proposition~\ref{prop:existence-of-2-term-silting} says that  $\tau^{-1}_{A'}(S_4\oplus S_5) \oplus P_2^{A'}$ is one such $N$, which is verified by direct computation. 
\end{ExampleS}

\begin{ExampleS}
Let $A$ be the path algebra of the quiver $3\to 2\to 1$ with $L=\{3\}$, $R=\{1\}$. Then $Q'$ is the quiver $2\to 1$ and $Q''$ is the quiver with only one vertex $2$. Obviously, $Q''$ is isomorphic to $\overrightarrow{\mathbb{A}}_1$ and is predecessor-closed in $Q''$. Moreover, there are no paths from $2$ to $3$. Therefore by Proposition~\ref{prop:existence-of-2-term-silting}, there is no $A$-module $N$ such that $P_3[1]\oplus N\oplus P_1$ is a 2-term silting complex over $A$ and $N$ is not projective as $A$-module. Indeed, otherwise, $N\oplus P_1$ is a tilting $A'$-module which implies $N=P_2^{A}$, a contradiction.
\end{ExampleS}

\subsection{Construction of 2-term silting complexes}
\label{ss:construction-of-2-term-silting}

Let $Q$ be a finite acyclic quiver and $(L,R)$ be a pair of non-empty subsets of $Q_0$ satisfying the condition (S1). We define a new subset $K$ of $Q_0$ such that $m\in K$ if and only if $m$ is a proper predecessor of some $l\in L$. Note that $K\cap L=\emptyset=K\cap R$.

\begin{PropositionS}\label{All possible N}
Let $A=kQ$ and  $(L,R)$ be a pair of disjoint vertices subsets of $Q_0$ such that there exists some $A$-module $N$ makes $\mathbf{P}=P_L[1]\oplus N\oplus P_R$ be a 2-term silting complex with $\text{add}(N)\cap \mathscr{P}=0$. 
Then all such $N$ are of the form $N=\tau ^{-1}_{A'}N'\oplus P^{A'}_{K'}$ where $P_{K'}^{A'}$ is the projective $A'$-module corresponding to $K'$ with $K'$ being a subset of $K$, and $N'$ runs over all tilting $A'''$-modules which do not have non-injective $A'''$-module as a summand where $A'''=kQ'''$ with $Q'''$ obtained from $Q'$ by deleting the vertices belonging to $R\cup K'$ and the related arrows. 
\end{PropositionS}
\begin{proof}
For each $N$ satisfies the assumption, decompose $N=N_1\oplus P_J$ such that $P_J$ is the maximal summand of $N$ which is contained in $\text{add}(A')$. Since $\text{add}(N)\cap\mathscr{P}_A=0$, we know $P_J=P_{K'}^{A'}$ for some $K'\subset{K}$. 
Then $N_1\oplus P_J\oplus P_R$ is a tilting $A'$-module with $\text{add}(N_1)\cap\mathscr{P}_{A'}=0$ and $P_J\oplus P_R\in\text{add}(A')$. The the conclusion follows from Lemma \ref{Tilting for suquivers}.

Take each $K'\subset K$, obviously, $P_{K'}^{A'}$ is projective over $A'$ but not projective over $A$. 
For each tilting $A'''$-module $N'$ such that $N'$ does not have non-zero injective $A'''$-module as a summand, we know by Lemma \ref{Tilting for suquivers} that $\tau^{-1}_{A'}N'\oplus P_{K'}^{A'}\oplus P_R$ is a tilting $A'$-module. Obviously, $\tau^{-1}_{A'}N'$ is not a projective $A'$-module. 
Thus,  $N=\tau ^{-1}_{A'}N'\oplus P^{A'}_{K'}$ satisfies the conditions. 
\end{proof}

\section{When a silted algebra is tilted}
\label{s:when-a-silted-algebra-is-tilted}

In this section, we give a combinatorial criterion to tell when the endomorphism algebra of a 2-term silting complex over a path algebra is tilted. We also determine the tilting type.

\subsection{A combinatorial criterion}
\label{ss:combinatorial-criterion}

Let $Q$ be a finite acyclic quiver. Let $\mathbf{P}$ be a 2-term silting complex over $A=kQ$ and $B=\End_{K^b(\proj A)}(\mathbf{P})$.
We have the following criteria for $B$ being tilted. Especially the condition (S2) in Section~\ref{ss:combinatorial-conditions} and its equivalent condition in~\ref{lem:equivalent-conditions-for-(S2)} are very useful.

\begin{TheoremS}
\label{Conditions for being tilted}
\label{thm:combinatorial-criterion-for-B-being-tilted}

The following conditions are equivalent:
\begin{itemize}
\item[{\rm (i)}] $B$ is tilted;
\item[{\rm (ii)}] each double section $\triangle_i$ constructed in Theorem \ref{Double sections of silted algebras} is a section;
\item[{\rm (iii)}] the condition (S2) is satisfied, \ie $L'\cap R'=\emptyset$;
\item[{\rm (iv)}] $|\triangle|=|Q_0|$.
\end{itemize}
\end{TheoremS}

To prove this theorem, we need an auxiliary result. 

\begin{LemmaS}\label{Different projectives}

Let $i,j\in Q_0$. If $F(P_i[1])$ is non-zero, then $F(P_i[1])\cong F(P_j[1])$ implies $P_i\cong P_j$. 
\end{LemmaS}
\begin{proof}
Consider the canonical sequence of $P_i$ induced by the torsion pair $(\cT(\mathbf{P}),\cF(\mathbf{P}))$: $$\xymatrix@1{
0\ar[r] &tP_i\ar[r]& P_i\ar[r]& P_i /tP_i\ar[r]& 0.}$$  
Applying the functor $F$ to this canonical sequence, we obtain  $F(P_i[1])\cong F((P_i/tP_i)[1])$. Similarly, we have $F(P_j[1])\cong F((P_j/tP_j)[1])$. Then $F(P_i[1])\cong F(P_j[1])$ implies $F((P_i/tP_i)[1])\cong F((P_j/tP_j)[1])$. 
According to Theorem \ref{Silting theorem}, we have  $P_i/tP_i\cong P_j/tP_j$. However, the canonical sequences show that $P_i, P_j$ are projective covers of $P_i/tP_i$ and $P_j/tP_j$, respectively. So $P_i\cong P_j$.
\end{proof}

\begin{proof}[Proof of Theorem~\ref{Conditions for being tilted}]
[(i)$\Leftrightarrow$(ii)] This is Theorem~\ref{Double sections of silted algebras}.

[(ii)$\Rightarrow$(iii)] Suppose that $L'\cap R'\neq \emptyset$ and $m$ is an element of $L'\cap R'$. Then
Lemma \ref{AR theory} and Theorem \ref{Double sections of silted algebras} imply that both $F(P_m[1])$ and $F(\nu P_m)$ are non-zero and are contained in $\triangle$.
Moreover, we have $\tau F(\nu P_m)=F(P_m[1])$, which implies that they are in the same double section $\Delta_i$ for some $1\leq i\leq r$ and $|\triangle_i\cap \mathscr{O}(F(\nu P))|\geq 2$. Thus, $\triangle_i$ is not a section.  

[(iii)$\Rightarrow$(ii)] Suppose $L'\cap R'=\emptyset$.  According to the definitions of double sections and  sections, in order to prove the conclusion, we just need to show that there are no almost split sequences whose  starting and terminating terms are both contained in $\triangle$. 
According to the last statement of Lemma \ref{AR theory}, it is enough to show that  
there are no almost split sequences of the following three forms: 
\begin{itemize}
\item[(1)] $0\to F(P_i[1])\to M\to F(P_j[1])\to 0$ with $i,j\in L'$; 
\item[(2)] $0\to F(\nu P_i)\to N\to F(\nu P_j)\to 0$ with $i,j\notin L'$;
\item[(3)] $0\to F(\nu P_i)\to K\to F(P_j[1])\to 0$ with $i\notin L'$ and $j\in L'$. 
\end{itemize}
For the first case, we have $j\notin L$, otherwise $F(P_j[1])$ is projective which leads to a contradiction, so $j\notin L\cup R$ by Lemma~\ref{lem:equivalent-conditions-for-(S2)}. 
However, then according to Lemma \ref{AR theory}, the almost split sequence is in a wrong form, \ie this is impossible. 
By the same means, we can show there are no almost split sequences of the second form. 
Regarding the third form, thanks to Lemma \ref{AR theory} again,  the form of the almost split sequences implies $F(P_j[1])=F(P_i[1])$. Then according to Lemma  \ref{Different projectives}, we have $i=j$, a contradiction. 

[(iii)$\Leftrightarrow$(iv)] This is because $|\triangle|=|Q_0|+|L'\cap R'|$.
\end{proof}

\subsection{The tilting type}
Let $Q$ be a finite acyclic quiver and $A=kQ$. Let $\mathbf{P}$ be a 2-term silting complex over $A$ and $B=\End_{K^b(\proj A)}(\mathbf{P})$.

Assume that the condition (S2) is satisfied, \ie $L'\cap R'=\emptyset$. By Theorem~\ref{Conditions for being tilted}, each double section $\triangle_i$ is a section and $B$ is tilted of type $\End_B(T_\triangle)\cong k\triangle^{op}$. The next result describes the quiver $\triangle^{op}$.
Notice that in this case, $\triangle$ consists of $F(P_i[1])$ with $i\in L'$ and $F(\nu P_j)$ with $j\notin L'$. We then identify a vertex of $\triangle$ with the corresponding vertex of $Q$. Let $\delta_{L,R}(Q)$ be the quiver obtained from $Q$ by deleting all arrows from $L$ to $R$. By Lemma~\ref{lem:arrows-from-L'}, any arrow with source in $L'$ and target not in $L'$ has source in $L$ and target in $R$. In particular, $L'$ becomes successor-closed in $\delta_{L,R}(Q)$.

\begin{TheoremS}
\label{Main theorem 1}
\label{thm:tilting-type}

We have $\triangle^{op}=\mu_{L'}(\delta_{L,R}(Q))$ and $B$ is tilted of type $k\mu_{L'}(\delta_{L,R}(Q))$.
\end{TheoremS}

In Section~\ref{s:classification-2}, we will give a more conceptual explanation of this result using the intermediate algebra $k\delta_{L,R}(Q)$.

\begin{proof}
In view of Remark~\ref{rem:section=>tilted}, the second statement follows from the first one. Next we prove the first statement. 
There are four cases:

Case 1: If $i,j\in L'$, then by Lemma~\ref{AR theory}, the arrows from $F(P_j[1])$ to $F(P_i[1])$ in $\triangle$ are in bijection with a basis of irreducible homomorphisms $P_j\in\text{add}(\rad P_i)$, which are in bijection with arrows $i\to j$ in $Q$.

Case 2: If $i,j\notin L'$, then by Lemma~\ref{AR theory}, the arrows from $F(\nu P_j)$ to $F(\nu P_i)$ in $\triangle$ are in bijection with a basis of irreducible homomorphisms $\nu P_i\in\text{add}(\nu P_j/\soc(\nu P_j))$, which are in bijection with arrows $i\to j$ in $Q$.

Case 3: If $i\in L'$ and $j\notin L'$, then by Lemma \ref{AR theory},  the arrows $F(P_j[1])\to F(\nu P_i)$ in $\triangle$ are in bijection with a basis of irreducible homomorphisms $\nu P_j\in\text{add}(\nu P_i/\soc(\nu P_i))$, which are in bijection with the arrows $j\to i$ in $Q$.

Case 4: If $i\notin L'$ and $j\in L'$, then there are no arrows $ F(P_j[1])\to F(\nu P_i)$ in $\triangle$, because $\Hom_B(F(P_j[1]),F(\nu P_i))=0$ for $F(P_j[1])\in\cX(\mathbf{P})$ and $F(\nu P_i)\in\cY(\mathbf{P})$. 
\end{proof}

\subsection{The case of 2-term tilting complexes}
Let $Q$ be a finite acyclic quiver and $A=kQ$. Let $\mathbf{P}$ be a 2-term silting complex over $A$ and $B=\End_{K^b(\proj A)}(\mathbf{P})$.

\begin{LemmaS}
\label{lem:condition-for-tilting}
The following conditions are equivalent:
\begin{itemize}
\item[{\rm (i)}] $\mathbf{P}$ is a 2-term tilting complex, that is, $\Hom_{K^b(\proj A)}(\mathbf{P},\mathbf{P}[-1])=0$ in addition;
\item[{\rm (ii)}] the condition (S3) is satisfied, \ie there are no paths from $L$ to $R$.
\end{itemize}
If these conditions are satisfied, then $B$ is tilted of type $k\mu_{L'}(Q)$.
\end{LemmaS}
\begin{proof}
Both (i) and (ii) are equivalent to the condition $\Hom_{kQ}(P_R,P_L)=0$, so they are equivalent. If (S3) is satisfied, then (S2) is satisfied, it then follows from Theorem~\ref{thm:tilting-type} that $B$ is tilted of type $k\mu_{L'}(Q)$, because $\delta_{L,R}(Q)=Q$ by (S3).
\end{proof}

For example, if $\mathbf{P}$ is a minimal projective resolution of a tilting $kQ$-module $T$, then $B\cong \End_{kQ}(T)$ is tilted of type $kQ$, as expected also by Lemma~\ref{lem:condition-for-tilting}.

\begin{CorollaryS}
\label{cor:condition-for-tilting}
Assume that $B$ is tilted. Then the following conditions are equivalent:
\begin{itemize}
\item[{\rm (i)}] $\mathbf{P}$ is a 2-term tilting complex;
\item[{\rm (ii)}] the condition (S4) is satisfied, \ie there are no arrows from $L$ to $R$;
\item[{\rm (iii)}] $B$ is derived equivalent to $kQ$.
\end{itemize}
\end{CorollaryS}
\begin{proof}

[(i)$\Leftrightarrow$(ii)] This follows from Lemma~\ref{lem:condition-for-tilting} and Lemma~\ref{lem:equivalent-conditions-for-(S2)}.

[(i)$\Rightarrow$(iii)] This follows from Rickard's theorem \cite[Theorem 6.4 and Corollary 8.3]{R1989}.

[(iii)$\Rightarrow$(ii)] By Theorem~\ref{thm:tilting-type}, $B$ is derived equivalent to $k\mu_{L'}(\delta_{L,R}(Q))$, which, by Proposition~\ref{prop:generalized-APR} and Proposition~\ref{prop:APR-vs-mutation}, is derived equivalent to $k\delta_{L,R}(Q)$. So the condition (iii) implies that $kQ$ and $k\delta_{L,R}(Q)$ are derived equivalent, and hence $Q$ and $\delta_{L,R}(Q)$ must have the same underlying graph, implies that there are no arrows from $L$ to $R$.
\end{proof}

In the rest of this subsection, we include some examples in which $\mathbf{P}$ is a 2-term tilting complex or $\mathbf{P}$ is not a 2-term tilting complex but $B$ is tilted.

\begin{ExampleS}
Let $Q$ be the quiver $Q:3\to 2\to 1$. 

Consider the 2-term complex $\mathbf{P}=P_1[1]\oplus (P_1\to P_2)\oplus (P_1\to P_3)$. 
Direct computation shows that $\mathbf{P}$ is a 2-term tilting complex which is not a projective resolution of any  tilting module. And we have $L'=L=\{1\}$ and $R'=R=\emptyset$. Then according to Lemma~\ref{lem:condition-for-tilting}, we know that $B$ is tilted of type the path algebra of the quiver $\overline{Q}:\xymatrix@1{\bullet\ar[r]&\bullet&\bullet\ar[l]}$, which is obtained by reversing the direction of the arrow $2\to 1$ in $Q$. Indeed, $B=\End_{K^b(\proj A)}(\mathbf{P})$ is the path algebra of quiver $\xymatrix@1{\bullet\ar[r]&\bullet\ar[r]&\bullet}$ and the Auslander--Reiten quiver of $B$ is in the following way
$$\xymatrix@C=1em@R=1ex{&&\textcolor{red}{F(P_1[1])}\ar[dr]&&\\
&\textcolor{red}{F(I_2)}\ar[ur]\ar[dr]&&F(P_2[1])\ar[dr]&\\
F(S_2)\ar[ur]&&\textcolor{red}{F(I_3)}\ar[ur]&&F(P_3[1])
}$$
where we mark out the vertices of the section $\triangle$ with different color.
\end{ExampleS}

\begin{ExampleS}
Let $Q$ be a finite acyclic quiver and $i\in Q_0$ be a source of $Q$. Then $P_i[1]\oplus\bigoplus_{j\neq i}P_j$ is a 2-term silting complex over $kQ$ with endomorphism algebra $B=k\times kQ'$, where $Q'$ is the quiver obtained from $Q$ by deleting the vertex $i$. It is tilting if and only if $i$ is also a sink.
\end{ExampleS}

\begin{ExampleS}
Let $Q$ be the quiver:
$\xymatrix@C=2em@R=2ex
{&2\ar[dr]&\\
1\ar[rr]\ar[ur]&&3.
}$

Consider the 2-term complex $\mathbf{P}=P_3\oplus P_2[1]\oplus (P_2\to P_1)$. This is a 2-term silting complex but not a 2-term tilting complex. 
We have $L'=L=\{2\}$, $R=\{3\}$ and $R'=\{1,3\}$. 
Since $L'\cap R'=\emptyset$, it follows from Proposition \ref{Conditions for being tilted} that $B=\End_{K^b(\proj A)}(\mathbf{P})$ is tilted. Moreover, according to Theorem \ref{Main theorem 1}, we know $B$ is a tilted algebra of type  the path algebra of the quiver $2\to 1 \to 3$, which is obtained from $Q$ by deleting the arrow $2\to 3$ and reversing the direction of the arrow $1\to 2$. 

We can check that $B$ is the path algebra of the quiver $\xymatrix@1{1\ar[r]^{\alpha}&2\ar[r]^{\beta}&3}$ bound by $\alpha\beta=0$. And by checking the Auslander--Reiten quiver $\Gamma_B$ of $B$, we known the shape of the unique section of $\Gamma_B$ is of the form $\bullet \to \bullet\to \bullet$, which is just the one obtained by our conclusions.
\end{ExampleS}

\subsection{Examples of quivers for which all silted algebras are tilted}

The following proposition is a consequence of Lemma~\ref{lem:condition-for-tilting}, Lemma~\ref{ss:combinatorial-criterion} and Lemma~\ref{lem:equivalent-conditions-for-(S2)}. 

\begin{PropositionS}
\label{prop:three-cases}
Let $(L,R)$ be a pair of disjoint subsets of $Q_0$ satisfying the condition (ii) in Proposition~\ref{prop:existence-of-2-term-silting}. Then there are three cases: 
\begin{enumerate}
\item If the condition (S3) is satisfied, \ie there are no paths from $L$ to $R$, then any 2-term silting complex $\mathbf{P}$ with $(L(\mathbf{P}),R(\mathbf{P}))=(L,R)$ is a 2-term tilting complex and the corresponding silted algebra is tilted.
\item If there exist paths from $L$ to $R$ and each such path contains some arrow from $L$ to $R$, then any 2-term silting complex $\mathbf{P}$ with $(L(\mathbf{P}),R(\mathbf{P}))=(L,R)$ is not a 2-term tilting complex but the corresponding silted algebra is tilted.  
\item If there exists a path from $L$ to $R$ which does not contain any arrow from $L$ to $R$, then any 2-term silting complex $\mathbf{P}$ with $(L(\mathbf{P}),R(\mathbf{P}))=(L,R)$ is not a 2-term tilting complex and the corresponding silted algebra is strictly shod.
\end{enumerate}
\end{PropositionS}

Next, we provide three classes of quivers $Q$ such that all silted algebras of type $kQ$ are tilted. The first two are known and we give a new proof. The third one is new. For the first two classes, we need a technical lemma.

\begin{LemmaS}
\label{lem:linear-branch}
Let $Q$ be a finite acyclic quiver and $(L,R)$ be a pair of disjoint subsets of $Q_0$. If $Q$ has a full subquiver which is isomorphic to $\overrightarrow{\mathbb{A}}_m$ for some $m\geq 3$ such that its unique source belongs to $L$ and its unique sink belongs to $R$ and other vertices do not belong to $L\cup R$ and that each of its vertex other than the unique source and the unique sink has valency $2$ in $Q$, then the condition (ii) in Proposition~\ref{prop:existence-of-2-term-silting} fails.
\end{LemmaS}
\begin{proof}
Assume the condition (S1) is satisfied. We claim that the quiver $C$ obtained from this subquiver by deleting the unique source $i$ and the unique sink $j$ is a silting-resisting connected component of $Q''$. First, $C$ is a connected component of $Q''$. Secondly, it is isomorphic to $\overrightarrow{\mathbb{A}}_{m-2}$. Thirdly, $C$ is predecessor-closed in $Q'$, because the only immediate predecessor of the vertices of $C$ which is not in $C$ is $i$, which is removed in $Q'$. Fourthly, there are no paths in $Q$ from the source of $C$ to $L$. Indeed, any path from the source of $C$ to $L$ has to go through $j$, since all vertices of $C$ do not belong to $L$. But this produces a path from $j$ to $L$, contradicting to (S1).
\end{proof}

Below when we say that a finite dimensional $k$-algebra $B$ is tilted of type a graph $\Gamma$, we mean $B$ is tilted of type $kQ$ for some quiver $Q$ whose underlying graph is $\Gamma$.

\begin{CorollaryS}[{\cite[Corollary 1.5]{LZ2025}}]
\label{Another proof for the case A_n}

Let $Q$ be a quiver of type $\mathbb{A}_n$. Then all silted algebras of type $kQ$ are tilted of type $\mathbb{A}_{n_1}\times\cdots\times\mathbb{A}_{n_r}$, where $n_1+\ldots+n_r=n$.
\end{CorollaryS}
\begin{proof}
Let $(L,R)$ be a pair of subsets of $Q_0$ satisfying the condition (ii) in Proposition~\ref{prop:existence-of-2-term-silting}. We claim that the case (3) in Proposition~\ref{prop:three-cases} does not occur. As a consequence, all silted algebras of type $Q$ are tilted. Moreover, by Theorem~\ref{thm:tilting-type}, they are tilted of type $\mathbb{A}_{n_1}\times\cdots\times\mathbb{A}_{n_r}$, for some integers $n_1,\ldots,n_r$ with $n_1+\ldots+n_r=n$, because any connected component of a quiver obtained from $Q$ by deleting some arrows is of type $\mathbb{A}$. 

Let us prove the claim. Suppose that there exists a path $i\to \ldots\to j$ such that $i\in L$, $j\in R$ and the other vertices on this path do not belong to $L\cup R$. Then the full subquiver consisting of the vertices on the path satisfies the condition in Lemma~\ref{lem:linear-branch}, and hence the condition (ii) in Proposition~\ref{prop:existence-of-2-term-silting} fails, a contradiction.
\end{proof}

Another proof of Corollary~\ref{Another proof for the case A_n} can be found in \cite[Section 6]{XYZ2025}. The following corollary improves \cite[Corollary 1.6]{LZ2025} by showing that the case (4) in \cite[Corollary 1.6]{LZ2025} does not occur.

\begin{CorollaryS}[{\cite[Corollary 1.6]{LZ2025}}]
\label{Another proof for the case affine A_n}

Let $Q$ be a quiver of type $\tilde{\mathbb{A}}_n$. Then all silted algebras of type $kQ$ are tilted of type $\tilde{\mathbb{A}}_n$ or of type $\mathbb{A}_{n_1}\times\cdots\times\mathbb{A}_{n_r}$, where $n_1+\ldots+n_r=n$.
\end{CorollaryS}
\begin{proof}
Let $(L,R)$ be a pair of subsets of $Q_0$ satisfying the condition (ii) in Proposition~\ref{prop:existence-of-2-term-silting}. As in Corollary~\ref{Another proof for the case A_n} the case (3) in Proposition~\ref{prop:three-cases} does not occur. As a consequence, all silted algebras of type $Q$ are tilted. Moreover, by Theorem~\ref{thm:tilting-type}, they are tilted of type $\tilde{\mathbb{A}}_n$, or of type $\mathbb{A}_{n_1}\times\cdots\times\mathbb{A}_{n_r}$, for some integers $n_1,\ldots,n_r$ with $n_1+\ldots+n_r=n$, because any connected component of a quiver obtained from $Q$ by deleting some arrows is of type $\mathbb{A}$. 
\end{proof}

\begin{RemarkS}
For the tilting type in Corollary~\ref{Another proof for the case A_n} and Corollary~\ref{Another proof for the case affine A_n}, we only give the underlying graphs, but thanks to Theorem~\ref{thm:tilting-type}, we can also write down the quivers concretely.
\end{RemarkS}

\begin{CorollaryS}
\label{Easy observation}

Let $Q$ be a connected finite quiver such that each vertex of $Q$ is either a sink or a source. Then all silted algebras of type $kQ$ are tilted.
\end{CorollaryS}
\begin{proof}
In this case, there can not be any paths of length $\geq 2$ from $L$ to $R$. Therefore, the case (3) in Proposition~\ref{prop:three-cases} can not occur, and all silted algebras of type $Q$ are tilted.
\end{proof}

For an example of Corollary~\ref{Easy observation}, if $Q$ is the $3$-subspace quiver
\begin{center}
\begin{tikzpicture}
\node (00) at (0,0) {$2$};
\node (01) at(0,1) {$1$};
\node (15) at (1,0.5) {$3$};
\node (21) at(2,0.5) {$4$,};
\path [->] (01) edge (15);
\path [->] (21) edge (15);
\path [->] (00) edge (15);
\end{tikzpicture}
\end{center}
then all silted algebras of type $kQ$ are tilted.

\section{Classification of all silted algebra which are tilted: tilting case}
\label{s:classification-1}

Let $Q$ be a finite acyclic quiver and $A=kQ$. In this section, we give a classification of silted algebras of the form $\End_{K^b(\proj A)}(\mathbf{P})$, where $\mathbf{P}$ is a 2-term tilting complex over $A$. By Lemma~\ref{lem:condition-for-tilting}, these silted algebra are tilted.

\subsection{A tilting module}
Let $\mathbf{P}$ be a 2-term tilting complex over $A$ and $B=\End_{K^b(\proj A)}(\mathbf{P})$. Without loss of generality, we may assume that $\mathbf{P}$ is basic. Let $(L,R)=(L(\mathbf{P}),R(\mathbf{P}))$ and write $\mathbf{P}=P_L[1]\oplus N\oplus P_R$. Let $L'$ be the successor closure of $L$ against $R$. By Lemma~\ref{lem:condition-for-tilting} and Lemma~\ref{lem:equivalent-conditions-for-(S3)}, $L'$ is successor-closed.

We first notice that if $L=\emptyset$ or $R=\emptyset$, then $B$ is tilted of type $A$. 
Indeed, if $L=\emptyset$, then $\mathbf{P}=N\oplus P_R$ is a tilting $A$-module and hence $B$ is a tilted algebra of type $A$. If $R=\emptyset$, then both $\tau N$ and $\tau(P_L[1])=I_L$ are $A$-modules. It follows that $\tau\mathbf{P}$ is an $A$-module and hence is a tilting $A$-module. Therefore $B\cong \End_A(\tau\mathbf{P})$ is  a tilted algebra of type $A$. 

Next assume that the condition in Proposition~\ref{prop:generalized-APR} is satisfied for $V=L'$. Then $T_{L'}=\tau^{-1}P_{L'}\oplus\bigoplus_{j\notin L'} P_j$ is a tilting $A$-module with $\End_A(T_{L'})=k\mu_{L'}(Q)$. Let 
\[
\tilde{F}_{L'}:=\mathbb{R}\Hom_A(T_{L'},-)\colon \cd^b(A)\to \cd^b(k\mu_{L'}(Q))
\]
be the induced triangle equivalence. Let $X=I^{k\mu_{L'}(Q)}_L\oplus F_{L'}(N)\oplus P^{k\mu_{L'}(Q)}_{R}\in\modd k\mu_{L'}(Q)$.
The following lemma is clear by Lemma~\ref{lem:torsion-pair-induced-by-APR-tilting}.

\begin{LemmaS}
\label{lem:2-term-tilting=>tilting-module}
We have $X\cong \tilde{F}_{L'}(\mathbf{P})$ in $\cd^b(k\mu_{L'}(Q))$. In particular, $X$ is a tilting $k\mu_{L'}(Q)$-module.
\end{LemmaS}

As a consequence, we give an alternative proof for the implication (iii)$\Rightarrow$(i) of Theorem~\ref{thm:combinatorial-criterion-for-B-being-tilted}  and Theorem~\ref{thm:tilting-type} in the case when $\mathbf{P}$ is a 2-term tilting complex.

\begin{PropositionS}
\label{prop:tilting-type-2}
We have $\triangle^{op}=\mu_{L'}(Q)$ and $B$ is tilted of type $k\mu_{L'}(Q)$.
\end{PropositionS}
\begin{proof}
It is enough to prove the case when $Q$ is connected.

We first prove the second statement. If $Q$ is isomorphic to  $\overrightarrow{\mathbb{A}}_n$ for some $n$ and $L=Q_0$. $R=\emptyset$, $L'=Q_0$ and $\mu_{L'}(Q)=Q$. This case was treated in the beginning of this subsection. Otherwise, it follows by Lemma~\ref{lem:2-term-tilting=>tilting-module} that $B\cong\End_{k\mu_{L'}(Q)}(X)$ is tilted of type $k\mu_{L'}(Q)$.

Consider the composition $\tilde{F}_{\mathbf{P}}$ of the following two triangle equivalences
\[
\tilde{F}_{\mathbf{P}}\colon\xymatrix@C=7pc{
\cd^b(A)\ar[r]^(0.45){\mathbb{R}\Hom_A(T_{L'},-)} & \cd^b(k\mu_{L'}(Q))\ar[r]^(0.55){\mathbb{R}\Hom_{k\mu_{L'}(Q)}(X,-)} & \cd^b(B).
}
\]
We claim that $\tilde{F}_{\mathbf{P}}(\nu T_{L'})=T_\triangle$. Then the first statement follows from the second statement. 

Now we prove the claim. $\tilde{F}_{\mathbf{P}}$ is isomorphic to $\mathbb{R}\Hom_A(X\otimes^{\mathbb{L}}_{k\mu_{L'}(Q)}T_{L'},-)$. By Lemma~\ref{lem:2-term-tilting=>tilting-module}, we have $X\otimes^{\mathbb{L}}_{k\mu_{L'}(Q)}T_{L'}\cong \mathbf{P}$ in $\cd^b(A)$. Therefore $F=H^0\tilde{F}_{\mathbf{P}}$. Moreover, $\Hom_{K^b(\proj A)}(\mathbf{P},(P_{L'}[1]\oplus \bigoplus_{j\notin L'}\nu P_j))[m])=0$ if $m\neq 0$, because
\begin{align*}
\Hom(P_L[1],P_{L'}[m+1])&=\Hom(P_L,P_{L'}[m])=0~(m\neq 0),\\
\Hom(P_L[1],(\bigoplus_{j\notin L'}\nu P_j)[m])&=\Hom(P_L,(\bigoplus_{j\notin L'}\nu P_j)[m-1])=0~(m\neq 1),\\
\Hom(P_L[1],(\bigoplus_{j\notin L'}\nu P_j)[1])&=\Hom(P_L,(\bigoplus_{j\notin L'}\nu P_j))\cong \bigoplus_{j\notin L'}\Hom(P_j,P_L)=0,\\
\Hom(N\oplus P_R,P_{L'}[m+1])&=0~(m\neq -1,0),\\
\Hom(N\oplus P_R,P_{L'})&=\Hom(P_R,P_{L'})=0,\\
\Hom(N\oplus P_R,(\bigoplus_{j\notin L'}\nu P_j)[m])&=0~(m\neq 0).
\end{align*}
Here the third and the fifth equalities follow by Lemmas~\ref{lem:equivalent-conditions-for-(S3)} and \ref{lem:condition-for-tilting}. 
It follows that 
\[
\tilde{F}_{\mathbf{P}}(\nu T_{L'})=\tilde{F}_{\mathbf{P}}(P_{L'}[1]\oplus \bigoplus_{j\notin L'}\nu P_j)\cong F(P_{L'}[1])\oplus\bigoplus_{j\notin L'}F(\nu P_j)=T_\triangle.\qedhere
\]
\end{proof}

\subsection{The classification}
\label{ss:classification-tilting-case}
For a non-emtpy successor-closed subset $L'$ of $Q_0$, let $S(L')$ denote the set of sources of $L'$, which is considered as a full subquiver of $Q$, let $\mathscr{T}_{L'}(k\mu_{L'}(Q))$ denote the set of tilting $k\mu_{L'}(Q)$-modules which contains $I_{S(L')}^{k\mu_{L'}Q}$ as a direct summand and which has a direct summand isomorphic to $P_j^{k\mu_{L'}(Q)}$ for some $j\notin L'$, and let $\mathrm{2\text{-}tilt}_{L'}(A)$ denote the set of 2-term tilting complexes $\mathbf{P}$ over $A$ such that $L'$ is the successor closure of $L(\mathbf{P})$ and that $R(\mathbf{P})\neq \emptyset$.
Let $\mathscr{L}'$ be the set of non-empty subsets 
$L'$ of $Q_0$ such that $L'$ is successor-closed and there exists $r\notin L'$ such that there are no paths from $r$ to $S(L')$. 
The following theorem is the main result of this section.

\begin{TheoremS}
\label{thm:classification-tilting-case}
The following conditions are equivalent for a finite dimensional $k$-algebra $B$:
\begin{itemize}
\item[{\rm (i)}] $B$ is the endomorphism algebra of a 2-term tilting complex over $A$;
\item[{\rm (ii)}] $B$ is tilted of type $kQ$ or $B$ is isomorphic to the endomorphism algebra of a tilting module in $\mathscr{T}_{L'}(k\mu_{L'}(Q))$ for some $L'\in\mathscr{L}'$.
\end{itemize}
\end{TheoremS}

This theorem is an immediate consequence of the following lemma~\ref{lem:L'-from-2-term-tilting-complexes}.  We first prove an auxiliary result. Let $(L,R)$ be a pair of subsets of $Q_0$ satisfying the condition (ii) in Proposition~\ref{prop:existence-of-2-term-silting} and (S3). This is the condition under which there exists a 2-term tilting complex $\mathbf{P}$ over $A$ such that $(L(\mathbf{P}),R(\mathbf{P}))=(L,R)$. Let $\mathrm{2\text{-}tilt}_{L,R}(A)$ denote the set of isoclasses of $2$-term tilting complex $\mathbf{P}$ over $A$ such that $(L(\mathbf{P}),R(\mathbf{P}))=(L,R)$, and let $\mathscr{T}_{L,R}(k\mu_{L'}(Q))$ denote the set of isoclasses of tilting $k\mu_{L'}(Q)$-modules whose maximal direct summand in $\add(I_i^{k\mu_{L'}(Q)}\mid i\in L')$ is an additive generator of $\add(I_{L}^{k\mu_{L'}Q})$ and whose maximal direct summand in $\add(P_j^{k\mu_{L'}(Q)}\mid j\notin L')$ is an additive generator of $\add(P_{R}^{k\mu_{L'}Q})$.

\begin{LemmaS}
\label{lem:bijection-from-2-term-tilting-complexes-to-tilting-modules}
The triangle equivalence $\tilde{F}_{L'}\colon \cd^b(A)\to\cd^b(k\mu_{L'}(Q))$ induces a bijection
\[
\mathrm{2\text{-}tilt}_{L,R}(A)\longrightarrow\mathscr{T}_{L,R}(k\mu_{L'}(Q)),
\] 
which preserves endomorphism algebras.
\end{LemmaS}
\begin{proof} It is enough to prove that $\tilde{F}_{L'}$ induces the desired bijection for basic objects in both sets.
Let $\mathbf{P}\in \mathrm{2\text{-}tilt}_{L,R}(A)$ and write $\mathbf{P}=P_L[1]\oplus N\oplus P_R$. Then by Lemma~\ref{lem:2-term-tilting=>tilting-module}, $\tilde{F}_{L'}(\mathbf{P})=I^{k\mu_{L'}(Q)}_L\oplus F_{L'}(N)\oplus P^{k\mu_{L'}(Q)}_{R}$ is a tilting module, and by Lemma~\ref{lem:torsion-pair-induced-by-APR-tilting}, $F_{L'}(N)$ has no non-trivial direct summands in $\add(I_i^{k\mu_{L'}(Q)}\mid i\in L')$ or in $\add(P_j^{k\mu_{L'}(Q)}\mid j\notin L')$, namely, $\tilde{F}_{L'}(\mathbf{P})$ lies in $\mathscr{T}_{L,R}(k\mu_{L'}(Q))$. Therefore $\tilde{F}_{L'}$ induces a map
\[
\mathrm{2\text{-}tilt}_{L,R}(A)\longrightarrow\mathscr{T}_{L,R}(\mu_{L'}(Q)),
\] 
which is injective since $\tilde{F}_{L'}$ is an equivalence. 
Now for $T\in \mathscr{T}_{L,R}(k\mu_{L'}(Q))$ being basic, write $T=I^{k\mu_{L'}(Q)}_L\oplus N'\oplus P^{k\mu_{L'}(Q)}_{R}$, where $N'$ has no non-trivial direct summands in $\add(I_i^{k\mu_{L'}(Q)}\mid i\in L')$ or in $\add(P_j^{k\mu_{L'}(Q)}\mid j\notin L')$. Then $N'\in\cY(T_{L'})$ and $\tilde{F}_{L'}^{-1}(T)\cong P_{L}[1]\oplus F_{L'}^{-1}(N')\oplus P_R$ is a 2-term tilting complex over $A$. By Lemma~\ref{lem:torsion-pair-induced-by-APR-tilting}, $ F_{L'}^{-1}(N')$ has no non-trivial projective direct summands, so $\tilde{F}_{L'}^{-1}(T)$ lies in $\mathrm{2\text{-}tilt}_{L,R}(A)$. This shows that the above map is a bijection.
\end{proof}

\begin{LemmaS}\label{Characterization of L'} 
\label{lem:L'-from-2-term-tilting-complexes}

Let $L'\subset Q_0$ be a non-empty successor-closed subset. Then $\tilde{F}_{L'}$ induces a bijection
\[
\mathrm{2\text{-}tilt}_{L'}(A)\longrightarrow\mathscr{T}_{L'}(k\mu_{L'}(Q)),
\] 
which preserves endomorphism algebras.
Moreover, the following conditions are equivalent:
\begin{itemize}
\item[{\rm (i)}] $L'\in\mathscr{L}'$;
\item[{\rm (ii)}] $\mathrm{2\text{-}tilt}_{L'}(A)\neq\emptyset$;
\item[{\rm (iii)}] $\mathscr{T}_{L'}(k\mu_{L'}(Q))\neq\emptyset$. 
\end{itemize} 
\end{LemmaS}
\begin{proof}
The first statement follows from Lemma~\ref{lem:bijection-from-2-term-tilting-complexes-to-tilting-modules} by observing the equalities
\[
\mathrm{2\text{-}tilt}_{L'}(A)=\cup_{L,R} \mathrm{2\text{-}tilt}_{L,R}(A),~~\text{and}~~\mathscr{T}_{L'}(k\mu_{L'}(Q))=\cup_{L,R}\mathscr{T}_{L,R}(k\mu_{L'}(Q))
\]
where $(L,R)$ runs over all pairs of subsets of $Q_0$ satisfying the condition (ii) in Proposition~\ref{prop:existence-of-2-term-silting} and (S3) such that $R\neq \emptyset$ and $L'$ is the successor-closure of $L$.

The equivalence [(ii)$\Leftrightarrow$(iii)] follows from the first statement.

[(ii)$\Rightarrow$(i)] Suppose that there exists a 2-term tilting complex $\mathbf{P}\in \mathrm{2\text{-}tilt}_{L'}(A)$. Then $L'$ is the successor closure of $L$ and $R(\mathbf{P})\neq \emptyset$.  
It is obvious that $S(L')\subset L(\mathbf{P})$. Moreover, there are no paths from $R(\mathbf{P})$ to $L(\mathbf{P})$, in particular, there are no paths from $R(\mathbf{P})$ to $S(L')$. Therefore $L'\in\mathscr{L}'$. 

[(i)$\Rightarrow$(iii)] Suppose $L'\in\mathscr{L}'$ and let $\overline{R}$ denote the subset of $Q_0$ consisting of $r\notin L'$ such that there are paths from $r$ to $S(L')$.  Then
\begin{align*}
\Ext^1_{k\mu_{L'}(Q)}(I_{S(L')}^{k\mu_{L'}(Q)}, P_{\overline{R}}^{k\mu_{L'}(Q)})&=\Hom_{\cd^b(k\mu_{L'}(Q))}(I_{S(L')}^{k\mu_{L'}(Q)}, P_{\overline{R}}^{k\mu_{L'}(Q)}[1])\\
&=\Hom_{\cd^b(k\mu_{L'}(Q))}(\tilde{F}_{L'}(P_{S(L')}[1]), \tilde{F}_{L'}(P_{\overline{R}})[1])\\
&=\Hom_{\cd^b(kQ)}(P_{S(L')}, P_{\overline{R}})=0,
\end{align*}
namely, 
$I_{S(L')}^{k\mu_{L'}(Q)}\oplus P_{\overline{R}}^{k\mu_{L'}(Q)}$ is a partial tilting $k\mu_{L'}(Q)$-module. Any tilting $k\mu_{L'}(Q)$-module which contains $I_{S(L')}^{k\mu_{L'}(Q)}\oplus P_{\overline{R}}^{k\mu_{L'}(Q)}$ as a direct summand lies in $\mathscr{T}_{L'}(k\mu_{L'}(Q))$.
\end{proof}
\subsection{Tilting sequences}
\label{ss:decomposing-2-term-tilting}

Assume that $Q$ is connected.

A finite dimensional $k$-algebra $B$ is called an \textbf{iterated tilted algebra of type $A$} in the sense of \cite{AH1981} if there exist a sequence $A=A_0, A_1,\cdots,A_r=B$ of algebras and a sequence $T_0,T_1,\cdots, T_{r-1}$, which is called a \textbf{tilting sequence of length $r$}, where each $T_i$ is a tilting module over $A_i$ with endomorphism algebra isomorphic to $A_{i+1}$ such that the torsion pair induced by $T_i$ is splitting in mod $A_{i+1}$.

Let $\mathbf{P}$ be a $2$-term tilting complex over $A$ and $B=\End_{K^b(\proj A)}(\mathbf{P})$. If $Q$ is isomorphic to  $\overrightarrow{\mathbb{A}}_n$ for some $n$ and $L=Q_0$, then $\mathbf{P}=A[1]$ and $B=A$. Otherwise, by Lemma~\ref{lem:2-term-tilting=>tilting-module}, we have $X\otimes^{\mathbb{L}}_{k\mu_{L'}(Q)}T_{L'}\cong \mathbf{P}$ in $\cd^b(A)$, where $T_{L'}$ is a tilting module over $A$ and $X$ is a tilting module over $k\mu_{L'}(Q)=\End_A(T_{L'})$. Because $A$ and $k\mu_{L'}(Q)$ are both hereditary, it follows that the torsion pairs induced by $T_{L'}$ and $X$ are splitting. Therefore, $B$ is iterated tilted of type $A$ with a tilting sequence of length $2$.

\begin{CorollaryS}\label{Piecewise hereditary}
\label{cor:tilting-sequence}

$B$ is iterated tilted of type $A$ with a tilting sequence of length at most $2$.
\end{CorollaryS}

Note that $B$ is derived equivalent to $A$, that is, $B$ is \textbf{piecewise hereditary of type $A$} in the sense of \cite{HRS1988}.
According to \cite[Theorem 1]{HRS1988}, any piecewise hereditary algebra of type $A$ is iterated tilted of type $A$. Above we provide a concrete tilting sequence for $B$.

\section{Classification of  all silted algebras which are tilted: general case}
\label{s:classification-2}

Let $Q$ be a finite acyclic quiver and $A=kQ$. In this section, we give a classification of all silted algebras of type $A$ which are tilted.

\subsection{Reduction}
\label{ss:reduction-silting-tilting}
Let $(L,R)$ be a pair of subsets of $Q_0$ satisfying the condition (ii) in Proposition~\ref{prop:existence-of-2-term-silting}. Let $\bar{A}$ be the quotient of $A$ by the ideal generated by all paths from $L$ to $R$, and denote by $\pi$ the quotient map $A\to\bar{A}$.

Let $\mathbf{P}$ be a 2-term silting complex over $A$ with $(L(\mathbf{P}),R(\mathbf{P}))=(L,R)$.

\begin{LemmaS}
\label{lem:tiltingising-silting}
$\pi_*(\mathbf{P})$ is a 2-term tilting complex over $\bar{A}$ and $\pi_*$ induces an algebra isomorphism $\End_{K^b(\proj{A})}(\mathbf{P})\cong\End_{K^b(\proj\bar{A})}(\pi_*(\mathbf{P}))$.
\end{LemmaS}
\begin{proof}
First of all, $\pi_*(\mathbf{P})$ is a 2-term complex in $K^b(\proj\bar{A})$, because $\pi_*$ sends projective $A$-modules to projective $\bar{A}$-modules. So it suffices to show
\begin{align*}
\Hom_{K^b(\proj \bar{A})}(\pi_*(\mathbf{P}),\pi_*(\mathbf{P})[1])&=0,\\
\Hom_{K^b(\proj\bar{A})}(\pi_*(\mathbf{P}),\pi_*(\mathbf{P}))&\cong\Hom_{K^b(\proj{A})}(\mathbf{P},\mathbf{P}),\\
\Hom_{K^b(\proj \bar{A})}(\pi_*(\mathbf{P}),\pi_*(\mathbf{P})[-1])&=0.
\end{align*}

Without loss of generality, we may assume that $\mathbf{P}$ is basic. Write $\mathbf{P}=P_L[1]\oplus N\oplus P_R$. Then $\pi_*(\mathbf{P})=P_L^{\bar{A}}[1]\oplus N\oplus P_R$ by Lemma~\ref{lem:reduction-by-deleting-paths}.
For $m\in\mathbb{Z}$, by adjunction we have
\begin{align*}
\Hom_{K^b(\proj \bar{A})}(\pi_*(\mathbf{P}),\pi_*(\mathbf{P})[m])&\cong \Hom_{K^b(\proj A)}(\mathbf{P},\pi^*\pi_*(\mathbf{P})[m])\\
&\cong \Hom_{K^b(\proj A)}(P_L[1]\oplus N\oplus P_R,(P_L^{\bar{A}}[1]\oplus N\oplus P_R)[m]),
\end{align*}
where we consider $P_L^{\bar{A}}$ as an $A$-module via $\pi$. 

If $m=1$, then $\Hom_{K^b(\proj A)}(P_L[1]\oplus N\oplus P_R,(N\oplus P_R)[1])=0$ because $\mathbf{P}$ is silting. Moreover,
\begin{align*}
\Hom_{K^b(\proj A)}(P_L[1]\oplus N\oplus P_R,P_L^{\bar{A}}[2])=0
\end{align*}
because $A$ is hereditary.  So $\Hom_{K^b(\proj \bar{A})}(\pi_*(\mathbf{P}),\pi_*(\mathbf{P})[1])=0$.

If $m=0$, we want to show
\[
\Hom_{K^b(\proj A)}(P_L[1]\oplus N\oplus P_R,(P_L^{\bar{A}}[1]\oplus N\oplus P_R))\cong\Hom_{K^b(\proj A)}(P_L[1]\oplus N\oplus P_R,(P_L[1]\oplus N\oplus P_R)).
\]
It suffices to show
\[
\Hom_{K^b(\proj A)}(P_L[1]\oplus N\oplus P_R,P_L^{\bar{A}}[1])\cong\Hom_{K^b(\proj A)}(P_L[1]\oplus N\oplus P_R,P_L[1]),
\]
which follows from the first statement of Lemma~\ref{lem:compatibility-of-tilting-on-projectives}.

If $m=-1$, then
\[
\Hom_{K^b(\proj A)}(P_L[1]\oplus N\oplus P_R,(P_L^{\bar{A}}[1]\oplus N\oplus P_R)[-1])=\Hom_A(N\oplus P_R,P_L^{\bar{A}}).
\]
Applying $\Hom_A(N\oplus P_R,-)$ to the short exact sequence \eqref{ses:reduction} in the proof of Lemma~\ref{lem:compatibility-of-tilting-on-projectives} below we obtain an exact sequence
\[
\xymatrix@R=0.5pc@C=0.5pc{
0\ar[r] & \Hom_A(N\oplus P_R,K)\ar[r] & \Hom_A(N\oplus P_R,P_L)\ar[r] & \Hom_A(N\oplus P_R,P_L^{\bar{A}})\ar[r]
& \Ext^1_A(N\oplus P_R,K)=0.}
\]
Since $N$ has no projective summands and $K$ is projective, we have $\Hom_A(N\oplus P_R,K)=\Hom_A(P_R,K)$ and $\Hom_A(N\oplus P_R,P_L)=\Hom_A(P_R,P_L)$. Therefore the above short exact sequence becomes
\[
\xymatrix@R=0.5pc{
0\ar[r] & \Hom_A(P_R,K)\ar[r] & \Hom_A(P_R,P_L)\ar[r] & \Hom_A(N\oplus P_R,P_L^{\bar{A}})\ar[r] & 0.}
\]
The first map is an isomorphism due to the definition of $K$, and hence $\Hom_A(N\oplus P_R,P_L^{\bar{A}})=0$. So $\Hom_{K^b(\proj \bar{A})}(\pi_*(\mathbf{P}),\pi_*(\mathbf{P})[-1])=0$.
\end{proof}

\begin{LemmaS}
\label{lem:compatibility-of-tilting-on-projectives}
For $i\in L'$, we have an isomorphism $\Hom_{K^b(\proj A)}(\mathbf{P},P_i[1])\cong \Hom_{K^b(\proj \bar{A})}(\pi_*(\mathbf{P}),P_i^{\bar{A}}[1])$ of $B$-modules. For $j\notin L'$, we have an isomorphism $\Hom_{K^b(\proj A)}(\mathbf{P},I_j)\cong \Hom_{K^b(\proj \bar{A})}(\pi_*(\mathbf{P}),I_j^{\bar{A}})$ of $B$-modules.
\end{LemmaS}
\begin{proof}
For the first statement, consider the short exact sequence of $A$-modules
\begin{align}
\xymatrix{0\ar[r] & K \ar[r] & P_i \ar[r] & P_i^{\bar{A}}\ar[r] & 0},\label{ses:reduction}
\end{align}
where $K$ is the right ideal of $A$ generated by all paths from $i$ to $R$ which contain a path from $L$ to $R$. We have
$K=\bigoplus_{p}p A$, where $p$ runs over all paths $p=\alpha_1\cdots\alpha_r$ from $i$ to $R$ which contain a subpath from $L$ to $R$ such that the targets of $\alpha_1,\ldots,\alpha_{r-1}$ are not in $R$, and $pA\cong P_{t(p)}$ as $A$-modules, so $K\in\add(P_R)$.
Because there are no paths from $R$ to $L$, we have $\Hom_A(P_L,K)=0$. So by applying $\Hom_A(P_L,-)$ the the short exact sequence \eqref{ses:reduction}, we obtain
\[
\Hom_{K^b(\proj A)}(P_L[1],P_i[1])=\Hom_{K^b(\proj A)}(P_L[1],P_i^{\bar{A}}[1]).
\]
Next, applying $\Hom_A(N\oplus P_R,-)$ to the short exact sequence \eqref{ses:reduction} we obtain an exact sequence
\[
\xymatrix@R=0.5pc{
\Ext^1_A(N\oplus P_R,K)\ar[r] & \Ext^1_A(N\oplus P_R,P_i)\ar[r] & \Ext^1_A(N\oplus P_R,P_i^{\bar{A}})\ar[r] & 0.}
\]
Since $N\oplus P_R$ is a partial tilting $A$-module and $K\in\add(P_R)$, it follows that $\Ext^1_A(N\oplus P_R,K)=0$. So $\Ext^1_A(N\oplus P_R,P_i)\cong \Ext^1_A(N\oplus P_R,P_i^{\bar{A}})$, that is
\[
\Hom_{K^b(\proj A)}(N\oplus P_R,P_i[1])\cong \Hom_{K^b(\proj A)}(N\oplus P_R,P_i^{\bar{A}}[1]).
\]
Therefore
\begin{align*}
\Hom_{K^b(\proj \bar{A})}(\pi_*(\mathbf{P}),P_i^{\bar{A}}[1])&\cong\Hom_{K^b(\proj A)}(\mathbf{P},\pi^*(P_i^{\bar{A}})[1])\\
&=\Hom_{K^b(\proj A)}(\mathbf{P},P_i^{\bar{A}}[1])\\
&=\Hom_{K^b(\proj A)}(P_L[1]\oplus N\oplus P_R,P_i^{\bar{A}}[1])\\
&=\Hom_{K^b(\proj A)}(P_L[1]\oplus N\oplus P_R,P_i[1])\\
&=\Hom_{K^b(\proj A)}(\mathbf{P},P_i[1]).
\end{align*}

For the second statement, we have 
\begin{align*}
\Hom_{K^b(\proj \bar{A})}(\pi_*(\mathbf{P}),I_j^{\bar{A}})&= \Hom_{K^b(\proj \bar{A})}(P_L^{\bar{A}}[1]\oplus N\oplus P_R,I_j^{\bar{A}})\\
&=\Hom_{\bar{A}}(N\oplus P_R,I_j^{\bar{A}})\cong D((N\oplus P_R)e_j)\\
&\cong\Hom_{A}(N\oplus P_R,I_j)\\
&=\Hom_{K^b(\proj A)}(P_L[1]\oplus N\oplus P_R,I_j)\\
&=\Hom_{K^b(\proj A)}(\mathbf{P},I_j).\qedhere
\end{align*}
\end{proof}

As a consequence of Lemmas~\ref{lem:tiltingising-silting}~and~\ref{lem:compatibility-of-tilting-on-projectives}, we give an alternative proof for the implication (iii)$\Rightarrow$(i) of Theorem~\ref{thm:combinatorial-criterion-for-B-being-tilted}  and Theorem~\ref{thm:tilting-type}.

\begin{PropositionS}
\label{prop:tilting-type-general}
Assume that the condition (S2) is satisfied. Then 
$\triangle^{op}=\mu_{L'}(\delta_{L,R}(Q))$ and $B=\End_{K^b(\proj A)}(\mathbf{P})$ is tilted of type $k\mu_{L'}(\delta_{L,R}(Q))$.
\end{PropositionS}
\begin{proof}
By Lemma~\ref{lem:equivalent-conditions-for-(S2)}, the algebra $\bar{A}$ is hereditary and $\bar{A}=k\delta_{L,R}(Q)$. By Lemmas~\ref{lem:tiltingising-silting}~and~\ref{lem:compatibility-of-tilting-on-projectives}, we have $B\cong\End_{K^b(\proj\bar{A})}(\pi_*(\mathbf{P}))$ and $\triangle=\triangle_{\pi_*(\mathbf{P})}$, where $\triangle_{\pi_*(\mathbf{P})}$ is the union of double sections defined by the $2$-term silting complex $\pi_*(\mathbf{P})$ over $\bar{A}$. Then the desired result follows  by Proposition~\ref{prop:tilting-type-2}.
\end{proof}

We also include the following result.

\begin{LemmaS}
\label{lem:torsion-pair-under-reduction}
There are commutative diagrams
\[
\xymatrix@C=5pc{
\cT(\mathbf{P})\ar[r]^{\Hom(\mathbf{P},-)} & \cY(\mathbf{P})\\
\cT(\pi_*(\mathbf{P}))\ar[r]^{\Hom(\pi_*(\mathbf{P}),-)}\ar[u]^{\simeq}_{\pi^*} & \cY(\pi_*(\mathbf{P}))\ar@{=}[u]
}
~~\text{and}~~
\xymatrix@C=5pc{
\cF(\mathbf{P})\ar[r]^{\Hom(\mathbf{P},-[1])} & \cX(\mathbf{P})\\
\cF(\pi_*(\mathbf{P}))\ar[r]^{\Hom(\pi_*(\mathbf{P}),-[1])} \ar[u]^{\simeq}_{\pi^*} & \cX(\pi_*(\mathbf{P}))\ar@{=}[u]
}
\]
\end{LemmaS}
\begin{proof}
The commutativity of the diagram follows from adjunction
\[
\Hom(\pi_*(\mathbf{P}),-)\cong \Hom(\mathbf{P},\pi^*(-)).\qedhere
\]
\end{proof}

\subsection{A bijection between silting and tilting}
\label{ss:bijection-silting-tilting}

Let $L,R,\bar{A},\pi$ be as in the beginning of Section~\ref{ss:reduction-silting-tilting}. Let $\mathrm{2\text{-}silt}_{L,R}(A)$ denote the set of isoclasses of $2$-term silting complex $\mathbf{P}$ over $A$ such that $(L(\mathbf{P}),R(\mathbf{P}))=(L,R)$.
The notation $\mathrm{2\text{-}tilt}_{L,R}$ was defined in Section~\ref{ss:classification-tilting-case}.

Assume that the condition (S2) is satisfied, which is equivalent to the following conditions:
\begin{itemize}
\item[-] $\bar{A}$ is hereditary, 
\item[-] each path from $L$ to $R$ of length at least $2$ contains an arrow from $L$ to $R$ (Lemma~\ref{lem:equivalent-conditions-for-(S2)} (ii)),
\item[-] $B=\End_{K^b(\proj A)}(\mathbf{P})$ is tilted for any $\mathbf{P}\in\mathrm{2\text{-}silt}_{L,R}(A)$.
\end{itemize} 
Let $\bar{Q}=\delta_{L,R}(Q)$. Then $\bar{A}=k\bar{Q}$. 

\begin{TheoremS}
\label{thm:reducing-silting-to-tilting}
$\pi_*$ induces a bijection
\[
\mathrm{2\text{-}silt}_{L,R}(A)\longrightarrow \mathrm{2\text{-}tilt}_{L,R}(\bar{A}),
\]
which preserves endomorphism algebras.
\end{TheoremS}
\begin{proof}
In view of Lemma~\ref{lem:tiltingising-silting}, the map is well-defined and preserves endomorphism algebras. It remains to prove that the map is bijective. It is enough to prove this for basic objects in both sets.

For a $2$-term silting complex $\mathbf{P}=P_L[1]\oplus N\oplus P_R$ in $\mathrm{2\text{-}silt}_{L,R}(A)$, we have $\pi_*(\mathbf{P})=P^{\bar{A}}_L[1]\oplus N\oplus P_R$. This shows the injectivity. 

Any $2$-term tilting complex $\mathbf{Q}$ over $\bar{A}$ is of the form $\mathbf{Q}=P_L^{\bar{A}}[1]\oplus N\oplus P_R$, where $N\oplus P_R$ is a tilting module over $kQ'$, where$Q'$ is the quiver obtained from $Q$ by deleting the vertices in $L$, and is also the quiver obtained from $\bar{Q}$ by deleting the vertices in $L$. It follows that $\mathbf{P}=P_L[1]\oplus N\oplus P_R$ is a 2-term silting complex over $A$ and $\pi_*(\mathbf{P})=\mathbf{Q}$. This shows the surjectivity.
\end{proof}

Note that $\mathrm{2\text{-}silt}_{L,R}(\bar{A})=\mathrm{2\text{-}tilt}_{L,R}(\bar{A})$. Indeed, this follows by Lemma~\ref{lem:condition-for-tilting} because in $\bar{Q}$ there are no paths from $L$ to $R$.

\subsection{The classification}
\label{ss:the-classification-general}

\begin{TheoremS}
\label{thm:classification-general-case}
The following conditions are equivalent for a finite dimensional $k$-algebra $B$:
\begin{itemize}
\item[{\rm (i)}] $B$ is the endomorphism algebra of a 2-term silting complex over $A$ and $B$ is tilted;
\item[{\rm (ii)}] $B$ is tilted of type $A$, or $B$ is isomorphic to the endomorphism algebra of a tilting module in $\mathscr{T}_{L,R}(k\mu_{L'}(\delta_{L,R}(Q)))$ for some pair of non-empty subsets $(L,R)$ of $Q_0$ satisfying the condition (ii) of Proposition~\ref{prop:existence-of-2-term-silting} and (S2).
\end{itemize}
\end{TheoremS}
\begin{proof}
Note that the set of 2-term silting complexes $\mathbf{P}$ over $A$ such that $\End_{K^b(\proj A)}(\mathbf{P})$ is tilted is the union of the set of isoclasses of tilting $A$-modules, the set of isoclasses of the inverse Auslander--Reiten translate of tilting $A$-modules and $\mathrm{2\text{-}silt}_{L,R}(A)$, where $(L,R)$ runs over all pairs of non-empty subsets of $Q_0$ satisfying the condition (ii) of Proposition~\ref{prop:existence-of-2-term-silting} and (S2). Then the desired result follows from Theorem~\ref{thm:reducing-silting-to-tilting} and Lemma~\ref{lem:bijection-from-2-term-tilting-complexes-to-tilting-modules}.
\end{proof}


\Addresses

\end{document}